\documentclass[dvipsnames,11pt,reqno,twoside,final]{amsart}
\usepackage[a4paper,left=3cm,right=3cm,top=3cm,bottom=3cm]{geometry}
\usepackage[T1]{fontenc}
\usepackage[utf8]{inputenc}
\usepackage{xcolor}
\usepackage{amssymb,mathtools}  
\usepackage{eufrak}
\usepackage{yfonts}
\usepackage{dsfont}
\usepackage{enumitem}
\usepackage{subcaption}
\usepackage{centernot}
\usepackage{booktabs}

\usepackage{preamble/mhequ}

\usepackage{amsthm}

\newcounter{counterEnvMain}
\newcounter{counterEnvDefault}
\numberwithin{counterEnvDefault}{section}

\theoremstyle{plain}

\newtheorem{mainlemma}[counterEnvMain]{Lemma}
\newtheorem{lemma}[counterEnvDefault]{Lemma}
\newtheorem*{lemma*}{Lemma}

\newtheorem{maintheorem}[counterEnvMain]{Theorem}
\newtheorem{theorem}[counterEnvDefault]{Theorem}
\newtheorem*{theorem*}{Theorem}

\newtheorem{theoremA}{Theorem}

\newtheorem{proposition}[counterEnvDefault]{Proposition}
\newtheorem*{proposition*}{Proposition}

\newtheorem{corollary}[counterEnvDefault]{Corollary}
\newtheorem*{corollary*}{Corollary}

\newtheorem*{assumption*}{Assumption}

\newtheorem*{conjecture*}{Conjecture}

\theoremstyle{definition}

\newtheorem*{exercise*}{Exercise}

\newtheorem*{definition*}{Definition}

\newtheorem*{notation*}{Definition}

\newtheorem{remark}[counterEnvDefault]{Remark}
\newtheorem*{remark*}{Remark}

\newtheorem*{claim*}{Claim}

\newtheorem*{assertion*}{Assertion}

\usepackage{microtype}
\renewcommand\epsilon\varepsilon

\usepackage{hyperref}
\definecolor{colorlinks}{RGB}{0, 24, 168}
\definecolor{colorcites}{RGB}{0, 138, 118}
\hypersetup{
    colorlinks=true,
    linkcolor=colorlinks,
    citecolor=colorcites,
    urlcolor=colorlinks,
    pdfborder={0 0 0}
}

\usepackage{xargs}
\usepackage[colorinlistoftodos,prependcaption,textsize=tiny]{todonotes}

\newcommandx\work[2][1=]{\todo[linecolor=RoyalBlue,backgroundcolor=RoyalBlue!25,bordercolor=RoyalBlue,#1]{\textsc{todo} #2}}
\newcommandx\comment[2][1=]{\todo[linecolor=OliveGreen,backgroundcolor=OliveGreen!25,bordercolor=OliveGreen,#1]{\textsc{comment} #2}}
\newcommandx\mistake[2][1=]{\todo[linecolor=red,backgroundcolor=red!25,bordercolor=red,#1]{\textsc{mistake} #2}}
\newcommandx\improve[2][1=]{\todo[linecolor=orange,backgroundcolor=orange!25,bordercolor=orange,#1]{\textsc{improve} #2}}
\newcommandx\change[2][1=]{\todo[linecolor=yellow,backgroundcolor=yellow!25,bordercolor=yellow,#1]{\textsc{change} #2}}
\newcommandx\mem[2][1=]{\todo[linecolor=orange,backgroundcolor=orange!25,bordercolor=orange,#1]{\textsc{mem} #2}}
\newcommandx\status[2][1=]{\todo[linecolor=Blue,backgroundcolor=Blue!25,bordercolor=Blue,#1]{\textsc{Status} #2}}

\newcommand\lra{\longleftrightarrow}

\newcommand{\hf}{\mathsf{HF}}
\newcommand{\AT}{\mathsf{AT}}
\newcommand{\bfZ}{\mathbf{Z}}
\newcommand{\bfz}{\mathbf{0}}
\newcommand{\bfu}{\mathbf{1}}

\newcommand{\eps}{\epsilon}

\renewcommand\i{\mathrm{i}}

\newcommand{\sfw}{\mathsf{w}}
\newcommand{\e}{\mathrm{e}}
\newcommand{\om}{\omega}

\newcommand\ind[1]{\mathds{1}_{\{#1\}}}

\newcommand\C{\mathbb C}
\newcommand\D{\mathbb D}
\newcommand\E{\mathbb E}

\renewcommand\P{\mathbb P}

\newcommand\R{\mathbb R}

\newcommand\Z{\mathbb Z}

\newcommand\calC{\mathcal C}

\newcommand\calL{\mathcal L}

\newcommand\calT{\mathcal T}

\newcommand\frakc{\mathfrak c}

\mathtoolsset{showonlyrefs}

\makeatletter
\@namedef{subjclassname@2020}{\textup{2020} Mathematics Subject Classification}
\makeatother
\microtypesetup{expansion=false}

\title[Baxter formulas for 6-vertex and FK-percolation]{Baxter's formulas for planar critical FK-percolation with $q > 4$ and the isotropic antiferroelectric 6-vertex model}

\author{Lucas D'Alimonte}
\address{Institut Camille Jordan, Université Claude Bernard Lyon 1}
\email{dalimonte@math.univ-lyon1.fr}

\date{\today}

\usepackage{tikz}

\begin{document}

\maketitle

\begin{abstract}
We prove that the height at a fixed face of the 6-vertex model on $\Z^2$ has a discrete Gaussian distribution in the isotropic antiferroelectric regime (corresponding to the choice of parameters $a=b=1$ and $c>2$). 
Using the Baxter--Kelland--Wu coupling, we provide a rigorous derivation of Baxter's exact formulas for the critical magnetisation jump of the FK-percolation measure with wired boundary conditions for any $q>4$, as well as for the edge-density jump.
The result also has some consequences for the Ashkin--Teller model on its self-dual line in the regime $J < U$, for which a closed formula for the polarisation is derived. 
Moreover, we show that a finite-volume version of our argument provides a simple, quantitative, proof of the localisation of the height function with $\{0,1\}$ boundary conditions, uniformly in the domain, and in turn of the discontinuity of the phase transition of critical FK-percolation with $q>4$. 
The proofs use neither the Bethe ansatz nor the dichotomy result of Duminil-Copin, Sidoravicius and Tassion (Comm. Math. Phys., 2017). 
Finally, the asymptotic behaviour of these quantities when $q$ decreases to 4 is discussed. 
\end{abstract}

\setcounter{tocdepth}{2}

\makeatletter
\def\l@section{\@tocline{1}{0pt}{1em}{}{\bfseries}}
\def\l@subsection{\@tocline{2}{0pt}{4em}{}{}}
\makeatother

\makeatletter
\newcommand{\sectionstarwithouttoc}[1]{%
  \begingroup
  \let\addcontentsline\@gobblethree
  \section*{#1}%
  \endgroup
}
\makeatother


\tableofcontents

\section{Introduction}
\subsection{Preface}

Over the last century, the study of lattice spin systems and their phase transitions has been of central importance in probability theory and mathematical physics. 
In the planar setting, which will be adopted in this article, a vast zoo of models has been introduced and studied, 
including \emph{ice-type} arrow models (such as 6- and 8-vertex models), 
\emph{height-function} models, 
discrete spin systems (\emph{e.g.} Potts and Ashkin--Teller models),
or percolation-type models (FK-percolation).
All these models display specific behaviours, and are characterised by the existence of a \emph{phase transition}. 
Roughly speaking, when a parameter of the model (often referred to as the intrinsic \emph{temperature} of the system) reaches a certain threshold, 
the system undergoes a change of behaviour at the \emph{macroscopic} scale. 
At criticality, that is at the very temperature at which the above-mentioned change occurs, the behaviour of those models is extremely rich, 
and has been a long-standing object of mathematical investigation. 
Outstanding progress has been made recently; 
it is not our purpose to describe 
the whole state of the art in this very active field, 
but we nonetheless mention Smirnov's celebrated proof~\cite{conformal_Ising} of the conformal invariance of the Ising model, 
and the very recent proofs of convergence of the 6-vertex height function towards the Gaussian Free Field~\cite{GFF_cv}, of the conformal invariance of the 6-vertex height function~\cite{conformal_6V}, 
and of conformal invariance of the four-state Potts model~\cite{conformal_four_potts}, together with the derivation of its critical exponents~\cite{exponents_four_potts}.  

\medskip
\noindent
The results alluded to above regard the behaviour of some critical models, in the case of a \emph{continuous} phase transition. 
This article, however, studies the behaviour of some critical models, in the regime in which the phase transition is \emph{discontinuous} (sometimes called \emph{first order}). 
In that case, the phenomenology is qualitatively different as most of the order parameters of the models do not vanish at criticality. 
In a fascinating series of works~\cite{baxter_latent_heat,baxter_staggered_polarization,Baxter_mag}
Baxter derived remarkable explicit formulas for the order parameters of FK-percolation, 6-vertex and Potts models. 
The proof of these formulas relies on the integrable structure of these models at criticality.
We also refer to the monograph~\cite{baxter_book} for a comprehensive account of those methods.
Even though extremely innovative and celebrated in the mathematical physics community, 
Baxter's solution to this problem seems --- to the best of our knowledge --- to present steps that are not totally mathematically rigorous; 
a discussion is proposed below in the literature review subsection~\ref{sec:lit_review}. 

\medskip
\noindent
The purpose of this work is to rederive Baxter's formulas using a totally elementary method, that does not rely on integrability. 
In particular the main conceptual tool is the Baxter--Kelland--Wu (BKW) coupling, and we do not use Bethe ansatz-type computations.

\subsection{Main result: discrete Gaussian single-site marginal for the 6-vertex height function}

We state here our main results. 
We warn the reader that the derived formulas already appeared in the literature; a comprehensive discussion is to be found in the next literature review subsection~\ref{sec:lit_review}.

\subsubsection{Graph notation}

\begin{figure}
	\begin{center}
	\includegraphics[width =0.55\textwidth]{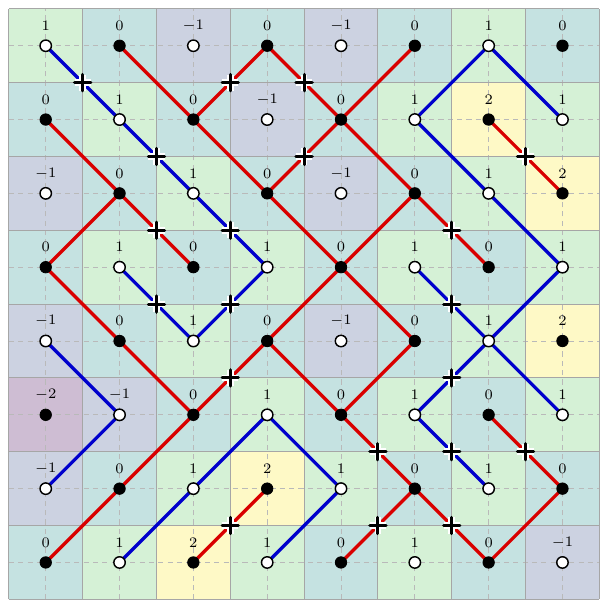}
	\caption{The different lattices in consideration. The primal percolation is depicted in red; it links the black vertices of $(\Z^2)^\bullet$.
	Similarly, the dual percolation is depicted in blue, and links the white vertices of $(\Z^2)^\circ$ .
	Finally, the height function lives on the faces of the plain, straight, smaller copy of $\Z^2$ with plain edges.
	The $\frakc$-type vertices are marked with crosses; observe that they correspond to the saddle points of the height function.}
	\label{fig:lattices}	
	\end{center}
\end{figure}

The conventions regarding lattices in the BKW coupling may vary in the literature. 
We will adopt the following one, described in Figure~\ref{fig:lattices}.

We start with the lattice $\Z^2$ equipped with its nearest-neighbour edges, with the convention that the \emph{faces} of the lattice $F(\Z^2)$ are centred at integer locations.
The faces of the lattice will carry the values of the \emph{6-vertex height function}, to be defined later. 
A face $(i,j)\in F(\Z^2)$ is called \emph{even} (resp. \emph{odd}) if $i+j \in 2\Z$ (resp. $i+j \in 2\Z+1$). 
The set of even faces can itself be equipped with its nearest-neighbour lattice structure: observe that this lattice is the image of $\Z^2$ under a rotation of $\pi/4$ and a dilation of $\sqrt 2$. 
We call this new lattice the \emph{primal lattice} and write $(\Z^2)^\bullet$.
Similarly, the set of odd faces equipped with its lattice structure will be called the \emph{dual lattice} and denoted by $(\Z^2)^\circ$.
The edges of the primal lattice (resp. dual lattice) will carry the primal (resp. dual) FK-percolation configuration.
We refer to 
Figure~\ref{fig:lattices} 
for explanation.

\subsubsection{The result for 6-vertex's height function}

We start by introducing the class of specific \emph{height functions} that we will be working with. 
Our notation is chosen according to~\cite{GP23}.

A \emph{domain} of $F(\Z^2)$ is a set of faces that is surrounded by a simple curve using edges of $\Z^2$.
If $D$ is a domain, define $V(D)$ to be the set of vertices of $\Z^d$ that belong to a corner of a face of $D$.  

We start by defining a \emph{height function} as a map $h : F(\Z^2) \to \Z$ such that $|h(f) - h(f')| = 1$ for any adjacent faces $f,f' \in F(\Z^2)$, and such that $h$ is even on the even faces.
Observe that necessarily, a height function is odd on the odd faces. 

A vertex $v$ of $\Z^2$ will be called \emph{$\frakc$-type} for a height function $h$ if $h(f_1^\bullet) = h(f_2^\bullet)$ and $h(f_1^\circ) = h(f_2^\circ)$, where $f_1^\bullet$ and $f_2^\bullet$ (resp. $f^\circ_1$ and $f_2^\circ)$
 are the two vertices of $(\Z^2)^\bullet$ (resp. $(\Z^2)^\circ$) at distance $\sqrt{2}/2$ from $v$. 
 In other terms, $\frakc$-type vertices correspond to saddle points for the height function. 

Let $c>0$ be a parameter, and $D$ be a finite domain of $F(\Z^2)$.
The law of the isotropic 6-vertex height function with parameter $c>0$, with $\{0,1\}$ boundary conditions on the domain $D$ is defined by the following formula.
For any height function $h$ coinciding with the height function defined by $h^{\{0,1\}}(f) = \ind{f \text{ is odd}}$ outside of the domain $D$,
\begin{equation}\label{equ:def_marginal_hf}
\hf^{\{0,1\}}_{D,c}[h] =\frac{ c^{\# \{ \frakc\text{-type vertices of } h\text{ in }D \}}}{\mathbf{Z}^{\{0,1\}}_{D,c}},
\end{equation}
where $\mathbf{Z}^{\{0,1\}}_{D,c}$ is the positive number normalising this measure to 1.
In the previous formula, the boundary condition $h^{\{0,1\}}$ matters in determining the type of the vertices of $\Z^2$ which have fewer than four adjacent faces contained in $D$. 
The following important infinite-volume limit result was proved in~\cite{GP23}. 
What is deep and remarkable is that the limit measure is independent of the parity of the sequence of domains used in the pre-limit. 

\begin{theoremA}[Flat $\{0,1\}$ state]
\label{thm:gibbs_hf}
Let $c > 2$. Then for any sequence of domains $(D_k)_{k\geq 0}$ exhausting $\Z^2$, the sequence of measures $\hf^{\{0,1\}}_{D_k, c}$ converges towards a Gibbs measure $\hf_c$, independent of the choice of the sequence $D_k$. 
This measure is invariant with respect to lattice translations preserving the parity. 
Furthermore, $\hf_c$ is invariant under the following transformation
\begin{equation}\label{equ:inv_odd_even}
(h_{(i,j)})_{(i,j)\in\Z^2} \mapsto (1-h_{(1-i,j)})_{(i,j)\in\Z^2}.  
\end{equation}
\end{theoremA}

\begin{proof}
This statement is contained in~\cite[Theorem 2.2]{GP23}.
\end{proof}

The invariance property of $\hf_c$ under the transformation given by~\eqref{equ:inv_odd_even} will be especially important in the rest of the argument. We are ready to state and prove our main result. 

\begin{maintheorem}\label{thm:gaussian}
Let $c > 2$, and define $\lambda$ to be the unique \emph{positive} solution of the equation 
\begin{equation}\label{equ:link_lambda_c}
\e^{\lambda/2}+\e^{-\lambda/2} = c.
\end{equation}
Then, for any face $f\in F(\Z^2)$ and any integer $k \in \Z$ having the same parity as $f$, 
\begin{equation}
\hf_c[ h(f) = k ] = \frac{\e^{-\lambda(k-\frac 1 2)^2}}{\mathbf{Z}_\lambda},
\end{equation}
where $\mathbf{Z}_\lambda = \sum_{k\in2\Z}\exp(-\lambda(k-\frac 1 2)^2) =  \sum_{k\in2\Z+1}\exp(-\lambda(k-\frac 1 2)^2)$.
\end{maintheorem} 

The proof of the main result will be done immediately below; conditionally on the next important result, that we call the \emph{reversal lemma}.
\begin{mainlemma}\label{lem:reversal}
Let $c>2$, and $\lambda> 0$ given by~\eqref{equ:link_lambda_c}. 
Then, for any face $f$ and any integer $k \in \Z$, 
\begin{equation}\label{equ:reversal}
\hf_c[h(f) = k] = \e^{2\lambda k} \hf_c[h(f) = -k]. 
\end{equation}
\end{mainlemma}

This result will be proved in Section~\ref{sec:gaussian} by a careful analysis of the BKW coupling. 
This lemma in hand, it turns out we can already give the proof of Theorem~\ref{thm:gaussian}.

\begin{proof}[Proof of Theorem~\ref{thm:gaussian}]
For the sake of simplicity, abbreviate $\bfz \coloneqq (0,0), \bfu \coloneqq (1,0)  \in F(\Z^2)$. 
We first treat the case of $f$ being an even face. 
Without loss of generality, we may assume that $f$ is actually equal to $\bfz$, as the measure is invariant under even translations. 
Let $k \in 2\Z$.
We write 
\begin{align*}
\hf_c[h(\bfz) = k+2] = \hf_c[h(\bfu) = -(k+1)]
& = \e^{-2\lambda(k+1)}\hf_c[h(\bfu) = k+1] \\
&= \e^{-2\lambda(k+1)}\hf_c[h(\bfz) = -k] \\
&= \e^{-2\lambda(2k+1)}\hf_c[h(\bfz)=k].
\end{align*}
The first and third equalities are due to~\eqref{equ:inv_odd_even}, while the second and last ones are due to~\eqref{equ:reversal}.
Let $n \in \Z_{>0}$. 
Iterating the preceding equation, we obtain that 
\begin{equation}
\frac{\hf_c[h(\bfz) = 2n]}{\hf_c[h(\bfz) = 0]} = \exp(-2\lambda\sum_{\ell=0}^{n-1} (4\ell+1) ) = \e^{-\lambda (2n - \tfrac 1 2)^2}\e^{\tfrac \lambda 4}. 
\end{equation}
This proves the result for positive $n$, 
as the value of $\hf_c[h(\bfz) = 0]$ is determined by summation.
The same computation with $n\in\Z_{<0}$ proves the result in the case of even faces.  
The case of $f$ being odd follows from~\eqref{equ:inv_odd_even}.
\end{proof}

A non-trivial corollary of Theorem~\ref{thm:gaussian} is the following formula, computing the so-called \emph{staggered polarisation} of the 6-vertex model.

\begin{corollary}[Staggered polarisation of the 6-vertex model]\label{cor:staggered}
Let $c>2$ and $\lambda > 0$ defined by~\eqref{equ:link_lambda_c}. 
Then, for any two $f,g$ neighbouring faces of $\Z^2$ such that $f$ is even,
\[
\hf_c[h(g)-h(f)] = \prod_{m \geq 1} \tanh^2(m\lambda).
\]
\end{corollary}

Theorem~\ref{thm:gaussian} has several consequences on various classical statistical mechanics models amongst which the critical FK-percolation model with $q>4$, and the Ashkin--Teller model on its self-dual line with $J <U$. 
This is the content of the next two subsections.

\subsection{Baxter's formula for critical FK-percolation}

The FK-percolation measure is a classical percolation model.
Its study was initiated more than fifty years ago, and the associated literature is nowadays quite substantial. 
We refer to the monographs~\cite{grimmett_RCM, HDC_lecture_notes, mano_FK} for a detailed presentation of the model. 

Let $p\in (0,1)$ and $q\geq 1$.
Let $G = (V(G),E(G))$ be a \emph{finite} subgraph of $(\Z^2)^\bullet$. 
A percolation configuration on $G$ is an element $\om \in \{0,1\}^{E(G)}$.
Any edge $e \in E(G)$ satisfying $\om(e) = 1$ (resp. $\om(e) = 0$) will be referred to as \emph{open} (resp. closed). 
For $\om$ a percolation configuration on $G$, we write $|\om|$ for the number of open edges in $\om$. 
For any two percolation configurations $\om, \xi \in \{0,1\}^{E((\Z^2)^\bullet)}$, define $k^\xi_G(\om)$ to be the number of vertex connected components (hereafter referred to as \emph{clusters}) of $\om_{|E(G)} \cup \xi_{|E((\Z^2)^\bullet)\setminus E(G)}$ intersecting $V(G)$. 
The FK-percolation measure in $G$ with boundary condition $\xi$ is defined as follows: 
\begin{equation}\label{equ:def_RCM}
\phi^{\xi}_{G,p ,q}[\om] = \frac{1}{\mathbf{Z}^\xi_{G,p,q}} \left(\frac{p}{1-p} \right)^{|\om|} q^{k^\xi_G(\om)},
\end{equation}
where $\mathbf{Z}^\xi_{G,p,q}$ is a normalising constant. 

Two boundary conditions are of specific interest: the \emph{free} one, for which $\xi \equiv 0$ on $E((\Z^2)^\bullet)$ and the \emph{wired} one, for which $\xi \equiv 1$ on $E((\Z^2)^\bullet)$.
In these cases, it is a classical fact~\cite{grimmett_RCM} that the measures can be extended to the full lattice by taking appropriate limits $G \nearrow (\Z^2)^\bullet$. 
Those measures will respectively be referred to as $\phi^0_{p,q}$ and $\phi^1_{p,q}$. 

We also introduce the \emph{magnetisation} function by defining:
\begin{equation}
\theta(p,q) \coloneqq \phi^1_{p,q}[ 0 \lra \infty].
\end{equation}
In the latter equation the event $\{0 \lra \infty\}$ corresponds to the fact that the connected component of the vertex $0$ has infinite cardinality. 
The \emph{critical parameter} $p_c(q)$ is defined as follows: 
\begin{equation}
p_c(q) = \inf \{p \in (0,1), \theta(p,q) > 0 \}. 
\end{equation}

In two dimensions, the value of the critical point was computed by Beffara and Duminil-Copin~\cite{BDC12} and shown to be equal to the \emph{self-dual} value $p_\mathsf{sd}(q) = \frac{\sqrt q}{1+\sqrt q}$. 
At criticality, let us abbreviate $\theta(p_c(q), q)$ by $\theta^\sfw_c(q)$.
We will also write $\phi^1$ (resp. $\phi^0$) for the critical wired (resp. free) infinite-volume limit measures.  
In the regime $q>4$, Baxter~\cite{Baxter_mag} remarkably derived an explicit closed formula for the critical magnetisation. 
We stress once again that a comprehensive review of Baxter's work will be provided in Subsection~\ref{sec:lit_review}. 
Our contribution is to provide an elementary derivation of Baxter's formula. 

\begin{maintheorem}[Baxter's magnetisation formula]\label{thm:magnetisation}
Let $q > 4$, and $\lambda>0$ the unique positive solution of the equation 
\begin{equation}\label{equ:link_lambda_q}
\e^{-\lambda}+\e^\lambda = \sqrt{q}.
\end{equation}
Then,
\begin{equation}
\theta^\sfw_c(q) = \prod_{\substack{m \geq 1 \\4\nmid m}} (1-\e^{-2\lambda m}).
\end{equation}
\end{maintheorem}

We can formulate the analogue of Corollary~\ref{cor:staggered} in the FK-percolation setting, and compute the \emph{edge-density jump} of the critical FK measure.
\begin{corollary}[Edge-density jump]
\label{cor:latent_heat}
Let $q>4$, and let $\lambda > 0$ be given by~\eqref{equ:link_lambda_q}.
For any primal edge $e \in E((\Z^2)^\bullet)$,
\begin{equation}
\phi^1[e \emph{\text{ is open}}] - \phi^0[e \emph{\text{ is open}}] = \tanh\big(\frac \lambda 2\big) \prod_{m \geq 1}\tanh^2(m\lambda).
\end{equation}
\end{corollary}

\subsection{The polarisation of the self-dual Ashkin--Teller model}

The Ashkin--Teller model was originally introduced in~\cite{Ashkin_Teller} as a four-component spin system, and the definition in terms of coupled Ising systems below was proposed by Fan~\cite{fan}.
The Ashkin--Teller measure on a finite subdomain $\Omega = (V(\Omega), E(\Omega))$ of $(\Z^2)^\bullet$ is supported on the sets of configurations $(\sigma,\sigma' ) \in \{\pm 1\}^{V(\Omega)}\times\{\pm 1\}^{V(\Omega)}$.
The measure is defined by the following formula, where $J \geq 0, U\geq0$ are the \emph{coupling constants}\footnote{This article focuses on the \emph{isotropic} and \emph{ferromagnetic} model. It could be defined in greater generality by allowing different coupling constants for $\sigma$ and $\sigma'$, possibly nonpositive.}:
\begin{equation}
\AT_{\Omega, J, U}[(\sigma, \sigma') ] = \frac{1}{\bfZ^{\AT}_{\Omega, J, U}}\exp \big( \sum_{\{xy\} \in E(\Omega)} \{ J(\sigma_x\sigma_y + \sigma'_x\sigma'_y) + U\sigma_x \sigma_y\sigma'_x\sigma'_y \} \big).  
\end{equation}
We also define the measure 
\begin{equation}
\AT^{\mathsf{free},+}_{\Omega, J, U}[(\sigma, \sigma') ] =   \AT_{\Omega, J, U}[(\sigma, \sigma')~|~ \{\sigma\sigma' = 1 \text{ on }\partial\Omega\} ],
\end{equation}
where $\partial \Omega$ denotes the internal vertex boundary of $\Omega$.

While we will not use those correspondences, let us note that by varying the coupling constants, the Ashkin--Teller model may be mapped to the classical Ising ($U=0$) and four-state Potts ($J=U$) models (see~\cite{fan}). 

The \emph{self-dual line} of the model was identified in~\cite{duality_AT}, and corresponds to the choice of couplings satisfying the equation: 
\begin{equation}\label{equ:self_dual_AT}
\sinh 2J = \e^{-2U}. 
\end{equation}

When $(J,U)$ lie on the self-dual line \emph{and} $J <U$, it was proved in~\cite{GP23} that if $\Omega_k$ exhausts the primal lattice $(\Z^2)^\bullet$, the sequence of measures $\AT^{\mathsf{free},+}_{\Omega_k, J, U}$ admits an infinite-volume limit measure, hereafter called $\AT^{\mathsf{free},+}_{J, U}$. 
For that measure, it was also demonstrated that while the $\sigma$ (or $\sigma'$) marginal exhibits a disordered behaviour characterised by the exponential decay of the correlations, the \emph{product} $\sigma\sigma'$ exhibits ferromagnetic ordering. 
The property mentioned above (exponential decay for the spins and ferromagnetic order for their product) was later extended to an open neighbourhood of the self-dual line in~\cite{ADG}.
Our next result is a computation of the \emph{polarisation} of the model. 

\begin{maintheorem}[Polarisation of the self-dual Ashkin--Teller model]\label{th:pol_AT}
Assume that $0<J<U$ satisfy the self-duality equation $\sinh 2J = \e^{-2U}$, and define $\lambda $ as the unique positive solution of the equation 
\begin{equation}\label{equ:link_lambda_j}
\coth 2J = \e^{\lambda/2}+\e^{-\lambda/2}.
\end{equation} 
Then, for any vertex $v \in V((\Z^2)^\bullet)$,
\begin{equation}
\AT^{\mathsf{free},+}_{J, U}[\sigma_v \sigma'_v ] = \prod_{m\geq 1} \tanh(\lambda(2m-1)). 
\end{equation}
\end{maintheorem} 

\subsection{A finite-volume argument for the localisation of the flat state and for the discontinuity of the phase transition of FK-percolation}

The external Theorem~\ref{thm:gibbs_hf} and our Theorem~\ref{thm:gaussian} concern the infinite-volume limit measure $\hf_c$.
However, we observe that the two symmetries used in their respective proofs can be exploited in finite volume.
This observation provides a soft and quantitative proof of the localisation of the height function. 


\begin{maintheorem}\label{thm:loc_height}
Let $c>2$ and $\lambda > 0$ given by~\eqref{equ:link_lambda_c}. 
Then, for any finite domain $D\subset F(\Z^2)$ such that $F(\Z^2)\setminus D$ is connected, 
for any face $f \in D$ and any $k \in \Z_{>0}$,
\begin{equ}
\hf^{\{0,1\}}_{D,c}[ |h(f)| > k ] \leq 2\e^{-2\lambda k}.  
\end{equ}
\end{maintheorem}

Finally, we state the announced consequence for the discontinuity of the phase transition of the FK-measure when $q>4$.

\begin{maintheorem}\label{thm:discontinuity}
Let $q>4$. 
Then, $\theta^\sfw_c(q) > 0$. 
Moreover, $\phi^1$-almost surely, the configuration $\om$ has a unique infinite cluster and all the clusters of $\om^*$ are finite. 
\end{maintheorem}

Theorem~\ref{thm:discontinuity} is of course not new. 
The statement was first proved in~\cite{duminil-copin_discontinuity_2021} using a rigorous Bethe ansatz technique, 
and later derived in~\cite{RS20} via a soft method, essentially relying on the analysis of the effect of the transformation $\lambda \mapsto -\lambda$ on the infinite-volume BKW coupling. 
The statement on the structure of primal and dual clusters in $\phi^1$ follows from the positivity of the magnetisation by very classical percolation arguments that are provided in Subsection~\ref{sec:structure}.
Our proof of Theorem~\ref{thm:discontinuity} is a finite-volume variation of~\cite{RS20}, and we will include a remark on how it follows from our method for completeness.
The interest of re-deriving those two well-known results in the present work is to observe that they free the paper from appealing to either the Bethe ansatz technique of~\cite{duminil-copin_discontinuity_2021} or the dichotomy result of~\cite{DC_continuity}. This will be discussed in more detail in subsection~\ref{sec:inputs}.

\subsection{Literature review}
\label{sec:lit_review}
\subsubsection{Baxter's work}

As mentioned in the Preface, all of those formulas already appear in various works of Rodney Baxter. 
In particular, the formula of Corollary~\ref{cor:staggered} appears in~\cite{baxter_staggered_polarization}, and the one of Corollary~\ref{cor:latent_heat} can easily be derived from~\cite{baxter_latent_heat}. 
The first of these references uses a full-row transfer matrix technique, while the second builds on the first together with the Temperley--Lieb equivalence~\cite{temperley_lieb} between the Potts model and a staggered version of the 6-vertex model. 
~\cite{baxter_staggered_polarization} relies on unverified assumptions, listed in §4 of the reference; in particular, the proof is performed conditionally on those unverified assumptions. 
Next was discovered the seminal BKW coupling~\cite{BKW} providing an explicit coupling between the critical random-cluster measure and the 6-vertex model. 
Finally, the formula for the magnetisation given in Theorem~\ref{thm:magnetisation} was provided in~\cite{Baxter_mag}, building on the \emph{corner transfer matrix} method developed in~\cite{Baxter_corner_I,Baxter_corner_II}. 
Again, the derivation of this formula relies on some unverified assumptions, amongst which the negligibility of the contribution of the small eigenvalues of the corner matrices. 
Finally, let us discuss the formula of Theorem~\ref{th:pol_AT}. 
To the best knowledge of the author, this formula was first conjectured in~\cite{barber_baxter} in the context of the spontaneous magnetisation of the 8-vertex model with the parameter $d = 0$. 
In that case, Wegner's duality relation between the Ashkin--Teller model and the 8-vertex model~\cite{wegner_duality} allows to interpret this quantity as the polarisation of the self-dual Ashkin--Teller. 
Barber--Baxter's formula was later derived in~\cite{Baxter_corner_I}, with the same caveat as discussed previously. 
Finally, we learnt after the writing of this article that Forrester had previously derived the Gaussian form of the 6-vertex heights in~\cite{forrester} (the model considered in this reference is formally the \emph{body-centred SOS model}, but it can be mapped to the 6-vertex model: this is the content of~\cite{VB}). Again, the derivation relies on~\cite{Baxter_corner_I}.
In any case, and while groundbreaking and extremely innovative, all these works rely on unproved assumptions, and may not be considered as fully mathematically rigorous. 
  
\subsubsection{Critical FK-percolation with $q>4$}

Amongst all those models, FK-percolation is perhaps the one that attracted the most attention over the last two decades. 
As mentioned previously, in two dimensions, the value of the critical parameter was shown to be equal to $\frac{\sqrt{q}}{1+\sqrt q}$ in~\cite{BDC12}.
The question of the \emph{continuity} of the phase transition, that is understanding whether $\theta^\sfw_c(q)$ is 0 or not, has attracted enormous attention in the last two decades. 
In two dimensions, it was finally settled in a remarkable series of works:~\cite{DC_continuity} first proved that $\theta^\sfw_c(q) = 0$ when $q \in [1,4]$, 
and the result was later complemented by~\cite{duminil-copin_discontinuity_2021} in which the authors proved that $\theta^\sfw_c(q) > 0$ when $q>4$. 
While the latter reference makes use of a complex technique known as the \emph{Bethe ansatz}, 
a shorter and much more elementary proof of the discontinuity of the phase transition was later provided by~\cite{RS20}.
A full classification of the Gibbs states of the critical FK-percolation model in the regime $q>4$ was eventually provided by~\cite{GM_gibbs}. 

The BKW coupling discussed above was an essential tool in the works~\cite{duminil-copin_discontinuity_2021,RS20}. 
Roughly speaking, the 6-vertex model enjoys locality properties and a stronger form of integrability; the BKW coupling may be used to transport some of the results proved in the 6-vertex model to critical FK-percolation. 
However, it should be mentioned that the opposite direction has also been studied in the literature. 
We mention~\cite{GP23}, the results of which will be of crucial importance for this work. 
In that paper, the authors used the properties of the critical wired state in FK-percolation when $q>4$ to obtain deep consequences on the 6-vertex height function and its Gibbs states. 
Finally, the BKW coupling has not only been used to derive the discontinuity of the phase transition; we briefly mention~\cite{dober2026discontinuoustransition2dpotts,dober2026discontinuoustransition2dpotts2} for the derivation of finer properties of the critical discontinuous phase, including its wetting properties, and~\cite{Lis22,GL25,exponents_four_potts,conformal_four_potts} for the use of the complex BKW correspondence in the case of the \emph{continuous} critical phase. 

\subsubsection{Vertex operator approach and algebraic Bethe ansatz}

\footnote{We warmly thank Karol K. Kozlowski for his kind guidance for the writing of this paragraph.}Roughly twenty years after Baxter's series of articles, the Kyoto school
developed the vertex operator approach to the correlation functions of the XXZ
chain. The computation relevant here is that of~\cite{DFJMN93}; a more systematic exposition is given in the book~\cite{JM95} (see also~\cite{JMMN92}). 
The approach works directly
in infinite volume and rests on the representation theory of
$U_q(\widehat{\mathfrak{sl}}_2)$. The space of states of the half-infinite
antiferroelectric chain is identified with a level-one highest weight module,
and, if one admits that the correlation functions satisfy the $q$KZ equations
(which was not proved at the time), vertex operators allow one to construct
their solutions. Although~\cite{JM95} does not discuss every point rigorously,
the manipulations of the (unbounded) vertex operators can be justified without
difficulty, see~\cite{Kac90}. The gap lies in the identification of the states
of the infinite system with those captured by the vertex operators. This
correspondence is indirect, and it is not proved, so that strictly speaking one
does not know which quantity of the lattice model is being computed. The
computation does yield Baxter's formula for the spontaneous magnetisation, but
it does not meet the standards of mathematical rigour.

Finally, the algebraic Bethe ansatz derivation of~\cite{IKMT99} is, to our understanding, the most constructive one.
It works on the periodic XXZ chain of even length $M$ in its massive
antiferromagnetic regime. It starts from an alternative definition of the
spontaneous magnetisation, which is not the natural one but makes the
computation simpler, and which was proposed as equivalent by Baxter. Namely, it
considers the two Bethe vectors $\Psi_1,\Psi_2$ of the zero-magnetisation
sector whose roots are real and whose quantum numbers are, respectively, the
symmetric ones and their shift by one unit, and the normalised matrix element
\begin{equation*}
  s_0(M) \;=\; \frac{\bigl|\langle \Psi_1 | \sigma_m^z | \Psi_2 \rangle\bigr|}
                    {\|\Psi_1\|\,\|\Psi_2\|}.
\end{equation*}
By the form factor formula of~\cite{KMT99}, $s_0(M)$ is a ratio of two
determinants of size $M/2$, and Baxter's formula is obtained as
$\lim_{M\to\infty} s_0(M)$. Everything in~\cite{IKMT99} is rigorous except for
the condensation of the Bethe roots, which had not been proved at the time.
This property was later established in~\cite{K18}, and then in~\cite{duminil-copin_discontinuity_2021} for what
pertains to the case considered in~\cite{IKMT99}. Conditionally on these
results, which are now available, the computation of~\cite{IKMT99} is rigorous.

What is not mathematically established, to the best of our understanding, is
the equivalence between this definition and the natural one, a gap already
present in Baxter's work. It amounts to the matrix element of the magnetisation
operator between the dominant state of the transfer matrix and the state whose
eigenvalue is exponentially close to the dominant one in the size of the
system. Proving the equivalence requires, first, an exchange of limits and,
second, the identification of the dominant and first subdominant states among
those constructed from solutions of the Bethe equations. The dominant state is
identified rigorously, essentially by the work of Yang and Yang~\cite{YY66}
(see e.g.~\cite{duminil-copin_discontinuity_2021}). For the subdominant state there is an obvious
conjecture, namely that it is $\Psi_2$, but no proof. In this direction,
the authors of~\cite{DGKS15} obtain that the
spontaneous magnetisation, defined as a matrix element following Baxter, is the
infinite-distance limit of a two-point function. That derivation is not fully
rigorous (there are convergence issues and questions of asymptotic completeness
of the Bethe ansatz). In particular, the
identification of $\lim_{M\to\infty} s_0(M)$ with the staggered magnetisation
of the symmetry-broken infinite-volume ground states, and in turn with the
staggered polarisation of Corollary~\ref{cor:staggered}, remains open. We
also mention that the existence of N\'eel order in the whole massive regime,
without a formula for the order parameter, was proved in~\cite{ADCW20} by
probabilistic methods close to those used here.

\subsection{Organisation of the paper, external inputs}

\subsubsection{External inputs}
\label{sec:inputs}

We now explain which external inputs are used in this article. 
The main results of this paper strongly rely on Theorem~\ref{thm:gibbs_hf} of~\cite{GP23}.
The latter reference uses exponential decay of the size of the dual clusters in the wired state for the planar FK-percolation measure. 
This property can be obtained by two different means:
\begin{enumerate}
\item Either appealing to~\cite{duminil-copin_discontinuity_2021} which proves it directly,
\item Or combining the discontinuity statement of~\cite{RS20} with the dichotomy result of~\cite{DC_continuity}. 
\end{enumerate}
In both cases, this fact uses some quite sophisticated machinery regarding percolation theory: indeed the first item is based on delicate Bethe ansatz analysis, while the second solution builds upon Russo--Seymour--Welsh theory. 
In Section~\ref{sec:free} we argue that the proof of Theorem~\ref{thm:gibbs_hf} can be made free of those two alternatives, by exploiting Theorems~\ref{thm:loc_height} and~\ref{thm:discontinuity}. 
Indeed the proofs of those two results are once again only based on the analysis of the BKW coupling and do not use any sophisticated technique. 
 
 \medskip
 \noindent
This point is the main reason for including Theorems~\ref{thm:loc_height} and~\ref{thm:discontinuity} in the present article: 
it is appealing to provide a proof of all the main statements that builds only on elementary techniques. 
However, the reader accepting to work with Bethe ansatz and/or RSW theory to use Theorem~\ref{thm:gibbs_hf} may safely skip Appendix~\ref{sec:finite_vol}. 

\medskip
\noindent
With Appendix~\ref{sec:finite_vol}, this work is almost self-contained (except for Section~\ref{sec:scaling}, which is a discussion using the computation of the correlation length of~\cite{duminil-copin_discontinuity_2021}). 
No other external input than Theorem~\ref{thm:gibbs_hf} and the existence of the BKW coupling is used, and we argued that Theorem~\ref{thm:gibbs_hf} may be proved by replacing the sophisticated inputs in~\cite{GP23} by our results of Appendix~\ref{sec:finite_vol}. 

\subsubsection{Organization of the paper}

In light of the preceding discussion, the paper is organized as follows.
Remember that Theorem~\ref{thm:gaussian} is proved, conditionally on the reversal identity given by Lemma~\ref{lem:reversal}. 
\begin{itemize}
\item Section~\ref{sec:gaussian} is mostly dedicated to the proof of Lemma~\ref{sec:gaussian}. 
The method of proof is very close to that of~\cite{RS20}; in particular we use their interpretation of the heights in the BKW coupling as a biased random walk on the cluster-tree of a FK configuration with an almost surely finite number of steps. 
\item Section~\ref{sec:consequences} is dedicated to show that all the quantities appearing in the statements regarding the other models in consideration (FK-percolation and Ashkin--Teller model) can be obtained as evaluations of the Fourier--Laplace transform of the height at 0 at specific parameters.
\item Section~\ref{sec:scaling} is a discussion of the asymptotic behaviour of the formulas obtained as $q \searrow 4$, and comparison with the scaling results of~\cite{scaling_relations} in the regime $q\in[1,4]$.
\item Appendix~\ref{sec:appendix_jacobi} is dedicated to technical computations of the values of the Fourier--Laplace transform of the single-height distribution at the parameters identified in Section~\ref{sec:consequences}.
\item Finally, Appendix~\ref{sec:finite_vol} is, as explained previously, dedicated to the proofs of Theorems~\ref{thm:loc_height} and~\ref{thm:discontinuity}. We also argue that the arguments based on the exponential decay on the proof of Theorem~\ref{thm:gibbs_hf} may be replaced by Theorems~\ref{thm:loc_height} and~\ref{thm:discontinuity}.
\end{itemize}

\section{Gaussian marginals for the 6-vertex height at 0 }
\label{sec:gaussian}

\subsection{Coupling between the heights and the critical FK measure}

In this section, we review the coupling described in~\cite{GP23,RS20}
between the 6-vertex height function with parameter $c>2$ and the critical wired random-cluster measure with parameter $q>4$, when 
$q$ and $c$ are linked by~\eqref{equ:link_lambda_c} and~\eqref{equ:link_lambda_q} with a shared value of $\lambda > 0$.
Equivalently, this amounts to the relation
\begin{equation}\label{equ:link_c_q}
\sqrt q = c^2-2.
\end{equation}

\subsubsection{The cluster tree construction}

Any primal edge $e^\bullet \in E((\Z^2)^\bullet)$ has a unique dual edge $e^\circ \in E((\Z^2)^\circ)$ that crosses it. 
Let $\om \in \{0,1\}^{E((\Z^2)^\bullet)}$. 
We define its \emph{dual} configuration $\om^* \in \{0,1\}^{E((\Z^2)^\circ)}$ by setting $ \om^*(e^\circ) = 1 - \om(e^\bullet)$. 
At criticality, by self-duality, it is the case that when $\om \sim \phi^1$, then $\om^*\sim \phi^0$. 

When $q>4$, it follows from Theorem~\ref{thm:discontinuity} that under $\phi^1$, 
the primal configuration $\om$ almost surely admits a unique infinite cluster, called $\calC_\infty$. 
Moreover, all the connected components of $\om^*$ are finite. 
In the following discussion, we restrict to configurations $\om$ satisfying this property.

Let $C$ be a primal or dual cluster, and $C'$ be a primal or dual cluster.
We say that $C$ and $C'$ are \emph{adjacent} if there exist two adjacent faces $f,g$ of the original lattice $\Z^2$, such that the center of $f$ (resp. of $g$) belongs to $C$ (resp. $C'$).
Observe that two adjacent clusters need to be of different types (one primal and one dual). 

As the infinite primal cluster is unique and all the dual clusters are finite, it is a topological fact that if $C$ and $C'$ are adjacent, then necessarily either $C$ is contained in a bounded connected component of $\R^2 \setminus C'$, 
or  $C'$ is contained in a bounded connected component of $\R^2 \setminus C$. 
In the former case, we write $C \prec C'$, while in the latter case we write $C' \prec C$. 
Furthermore, observe that for any \emph{finite} cluster $C$ of $\om$ or $\om^*$, there exists a unique (not necessarily finite) cluster $C'$ of $\om$ or $\om^*$ such that $C \prec C'$.
Call $C'$ the \emph{parent} of $C$, and $C$ a \emph{child} of $C'$.   

This observation implies that the set of clusters of $\om$ and $\om^*$ can be equipped with a tree structure. 
We root this tree at the infinite cluster of $\om$, which is the only cluster which does not have a parent, and call this object the \emph{cluster-tree} of $\om$. 
We refer to the cluster-tree of $\om$ as $\calT_\om$; 
more specifically, each edge of the cluster-tree shall be called $\vec{e}_{C \to C'}$, where $C, C'$ are adjacent clusters, and the edge is oriented from parent to child. 
For any cluster $C$ of $\om$ or $\om^*$, denote by $N(C)$ the random variable corresponding to the distance of $C$ to the root in $\calT_\om$, and observe that it is almost surely finite by the fact that all the primal or dual clusters other than $\calC_\infty$ are finite.
Observe that $N(C) = 0$ if and only if $C$ is equal to $\calC_\infty$, and also observe that $N(C)$ is even if and only if $C$ is a primal cluster. 


\subsubsection{The key coupling}

We are ready to describe the coupling that we will use to prove Theorem~\ref{thm:gaussian}.
The following formulation of the key coupling appears in~\cite{GP23}. 


\begin{proposition}\label{prop:coupling}
Let $q>4$ and $c> 2$ be defined by the relation~\eqref{equ:link_c_q}. 
Also recall the value of $\lambda > 0$ given by~\eqref{equ:link_lambda_c}. 
We define a random function $h$ by the following procedure:
\begin{enumerate}
\item Sample $\om \sim \phi^1$. 
\item Define a family of independent and identically distributed random variables $\{ B_{\vec{e}_{C \to C'}} \}$ indexed by all the oriented edges of $\calT_\om$, with the following distribution
\begin{equation}\label{equ:step_distr}
\P[B_{\vec{e}_{C \to C'}} = 1~\vert~\om] = 1 - \P[B_{\vec{e}_{C \to C'}} = -1 ~\vert~ \om] = \frac{\e^\lambda}{\e^{\lambda}+\e^{-\lambda}}.
\end{equation}
\item For any cluster $C$ (either dual or primal), define:
\begin{equation}
h_C = \sum_{k=0}^{N(C)-1}  B_{\vec{e}_{\calC_k \to \calC_{k+1}}},
\end{equation}
where $\calC_0 = \calC_\infty \to \calC_1 \to \dots \to \calC_{N(C)-1} \to \calC_{N(C)} = C$ is the unique path from $\calC_\infty$ to $C$ in the cluster-tree $\calT_\om$ (its length being $N(C)$ by definition). 
\item Finally, for any face $f$ of $\Z^2$, define $h(f)$ to be equal to $h_C$, where $C$ is the cluster of $\om$ or $\om^*$ containing the vertex at the center of $f$. 
\end{enumerate}
Then, $h \sim \hf_c$.
\end{proposition}

%
\begin{proof}
This exact coupling is described, in the same form, in the proof of~\cite[Lemma 6.2]{GP23}. 
In that case, and with the notation of~\cite{GP23}, the limiting measure for the height function is shown to be equal to the so-called $\hf^{0,1;\e^{\lambda/2}}_{\text{even}, c}$. 
We do not reintroduce this object as it is shown in~\cite[Proposition 6.1]{GP23} to coincide with $\hf_c$.
\end{proof}

\begin{remark}
As $\lambda > 0$, the increments of the height function between primal and dual interfaces given by~\eqref{equ:step_distr} can be seen to exhibit a bias towards $+1$.
This is due to the choice of boundary conditions $\{0,1\}$ on the holes of the infinite cluster $\calC_\infty$ (that is to say, the connected components of $\R^2\setminus \calC_\infty$).
If one were to exchange the roles of $\lambda$ and $- \lambda$ in~\eqref{equ:step_distr}, the coupling would still be valid but the limiting measure for the height function would be the flat $\{-1,0\}$ state of the 6-vertex height function. 
\end{remark}


\subsection{The reversal identity}

We are ready to give a proof of Lemma~\ref{lem:reversal}.

\begin{proof}[Proof of Lemma~\ref{lem:reversal}]
Let $f$ be a face of $\Z^2$, that we assume centred at a vertex $x \in V((\Z^2)^\bullet) \cup V((\Z^2)^\circ)$.
We sample $(\om,h)$ according to the coupling described in Proposition~\ref{prop:coupling}.
Recall the random variable $N(C)$ introduced in the preceding subsection; for brevity, we write $N$ for $N(\calC_f)$, where $\calC_f$ is the cluster of the vertex $x$ in $\om$ or $\om^*$, according to its parity.  
Note that $N$ is measurable with respect to $\om$. 

Conditionally on $\om$, $h(f)$ is the sum of $N$ independent $\pm 1$ random variables.
In particular, for\footnote{We conventionally interpret the binomial coefficient as being 0 if $|k| > N$ or if $N$ and $k$ do not have the same parity.} $k\in\Z$,
\begin{equation}
\P[ h(f) = k~\vert~\om] = \binom{N}{\frac{N+k}{2}}\frac{\e^{\lambda k}}{(\e^{-\lambda}+\e^{\lambda})^N} 
= \e^{2\lambda k} \binom{N}{\frac{N-k}{2}}\frac{\e^{-\lambda k}}{(\e^{-\lambda}+\e^{\lambda})^N} 
= \e^{2\lambda k}\P[ h(f) = -k~\vert~\om].
\end{equation} 
The proof follows by integrating over the FK configuration $\om$.
\end{proof}

\begin{remark}
Alternatively, one may see this lemma as analysing the effect of the transformation of the original BKW coupling of~\cite{BKW} defined by reversing the orientation of all the loops surrounding the vertex $x$. 
This transformation changes the sign of the height at $f$, and the bias $\e^{-2\lambda k}$ corresponds to the Radon--Nikodym derivative associated to this change of measure. 
\end{remark}

\section{Consequences for critical FK-percolation and self-dual Ashkin--Teller models}
\label{sec:consequences}

This section is dedicated to the proof of the remaining results Corollary~\ref{cor:staggered}, Theorem~\ref{thm:magnetisation}, Corollary~\ref{cor:latent_heat}, and Theorem~\ref{th:pol_AT}.
They will all be obtained by realising the quantities to be computed as evaluations of the \emph{Fourier--Laplace transform} of the heights at some special values of its parameter.

\subsection{The Fourier--Laplace transform of the heights}

For $z \in \C$, define
\begin{equation}
\calL_\lambda(z) \coloneqq \hf_c[\exp(zh(\bfz))]. 
\end{equation}
The relation between $c$ and $\lambda$ is still given by~\eqref{equ:link_lambda_c}.
An explicit computation of $\calL_\lambda$ is provided in the Appendix, Proposition~\ref{prop:fourier}; the proof uses Jacobi's triple product identity. 

We show that the Fourier--Laplace transform of the heights determines all the quantities appearing in Corollary~\ref{cor:staggered}, Theorem~\ref{thm:magnetisation}, Corollary~\ref{cor:latent_heat}, and Theorem~\ref{th:pol_AT}.

\subsection{Critical FK magnetisation}

The link between $\calL_\lambda$ and $\theta^\sfw_c(q)$ is made by the following statement. 

\begin{lemma}\label{lem:mag_fourier}
Let $q>4$ and $\lambda > 0$ be related by~\eqref{equ:link_lambda_q}. 
Then, 
\begin{equation}
\theta^\sfw_c(q) = \calL_\lambda(\i\frac \pi 2 - \lambda).
\end{equation}
\end{lemma}

\begin{proof}
We go back to the proof of Lemma~\ref{lem:reversal}, in which $h(\bfz)$ was realised as the sum of $N$ independent $\pm 1$ random variables of probability of being $+1$ equal to $\frac{\e^{\lambda}}{\e^{-\lambda}+\e^{\lambda}}$.
The Fourier--Laplace transform of such a random variable, which we will denote by $B_\lambda$ in what follows, can be easily computed: indeed for any $t \in \C$,
\begin{equation}
\E[\e^{tB_\lambda}] = \frac{\cosh(t+\lambda)}{\cosh \lambda}.
\end{equation}
Thus, we obtain the identity, valid for any $z \in \C$:
\begin{equation}\label{equ:looops_height}
\calL_\lambda(z) = \E\big[ \big( \frac{\cosh(z+\lambda)}{\cosh \lambda } \big)^N \big].
\end{equation}
The validity of this equation for any complex $z$ holds due to the estimate
\begin{equation}
\E[\big( \frac{\cosh(\Re z +\lambda)}{\cosh \lambda} \big)^N] = \calL_\lambda(\Re z) < +\infty,
\end{equation}
which holds by Theorem~\ref{thm:gaussian}.
It is immediate that $\theta^\sfw_c(q) = \P[N=0]$ in this coupling: indeed, $N$ counts the number of primal/dual interfaces separating 0 from the infinite cluster. 
Evaluation at $z = \i\frac \pi 2 - \lambda$ makes the numerator $\cosh(z+\lambda)$ equal to 0. 
We obtain $\theta^\sfw_c(q) = \calL_\lambda(\i\frac \pi 2 - \lambda)$. 
\end{proof}

Theorem~\ref{thm:magnetisation} now follows from the computations performed in the Appendix. 

\begin{proof}[Proof of Theorem~\ref{thm:magnetisation}]
The value of $\calL_\lambda\big(\frac{\i\pi}{2}-\lambda \big)$ is computed in Proposition~\ref{prop:fourier_evaluation} and given by~\eqref{equ:fourier_mag}.
\end{proof}

\begin{remark}
It is interesting to notice that~\eqref{equ:looops_height} allows to explicitly compute the distribution of the random variable $N$, which we recall counts the number of BKW loops (or the number of primal/dual interfaces) surrounding $x$. 
Indeed, when $z$ runs over $\C$, so does the quantity $\frac{\cosh(z+\lambda)}{\cosh \lambda }$, and thus the Fourier--Laplace transform of $N$ is determined by~\eqref{equ:looops_height}. 
\end{remark}

\subsection{Ashkin--Teller polarisation}

The case of the Ashkin--Teller polarisation is even simpler. 
Indeed, the link between $\calL_\lambda$ and $\AT^{\mathsf{free},+}_{J,U}[\sigma_0\sigma'_0]$ on the self-dual line in the regime $J<U$ is given by the following:

\begin{lemma}
Let $0<J<U$ satisfying the Ashkin--Teller self-duality condition given by~\eqref{equ:self_dual_AT}, and let $\lambda > 0$ be related to $J$ by~\eqref{equ:link_lambda_j}.
Then
\begin{equation}
\AT^{\mathsf{free},+}_{J,U}[\sigma_0\sigma'_0] = \calL_\lambda\big(\frac{\i\pi}{2}\big). 
\end{equation}
\end{lemma}

\begin{proof}
Let $c>2$ be related to $\lambda$ by~\eqref{equ:link_lambda_c}.
It is shown in~\cite[Proposition 8.1]{GP23} that under the measure $\hf_c$, for any even face $f\in F(\Z^2)$, the \emph{Rys spin} defined by
\begin{equation}\label{equ:polarisation_heights}
\sigma^\bullet_f = \begin{cases} 1 &\text{ if } h(f) \equiv 0,1 \mod 4 \\ -1 &\text{ if } h(f) \equiv 2,3 \mod 4 \end{cases}
\end{equation} 
is distributed as the product $\sigma_f\sigma_f'$ under the measure $\AT^{\mathsf{free},+}_{J,U}$. 
In the case $f = \bfz$, $h(\bfz)\in 2\Z$, and inspection of~\eqref{equ:polarisation_heights} thus reveals that:
\begin{equation}
\AT^{\mathsf{free},+}_{J,U}[\sigma_0\sigma'_0]  = \hf_c[\i^{h(\bfz)}] = \calL_\lambda\big(\frac{\i \pi}{2}\big). 
\end{equation}
\end{proof}

Again, the evaluation of the Fourier--Laplace transform at $\i\pi/2$ provides a proof of Theorem~\ref{th:pol_AT}.

\begin{proof}[Proof of Theorem~\ref{th:pol_AT}]
Translation invariance implies that it is sufficient to consider the polarisation at the face $\bfz$. 
The value of $\calL_\lambda\big(\frac{\i\pi}{2}\big)$ is computed in Proposition~\ref{prop:fourier_evaluation} and given by~\eqref{equ:fourier_AT}.
\end{proof}

\subsection{Edge-density jump for FK-percolation}

We finish with Corollaries~\ref{cor:staggered} and~\ref{cor:latent_heat}.

\begin{lemma}
Let $\lambda > 0$. 
\begin{enumerate}
\item For any $c>2$ linked to $\lambda$ by~\eqref{equ:link_lambda_c},
\begin{equation}
\hf_c[h(\bfu)-h(\bfz)] =1-2\calL'_\lambda(0).
\end{equation}
\item For any $q>4$ linked to $\lambda$ by~\eqref{equ:link_lambda_q},
\begin{equation}
\phi^1[e\text{ is open}] - \phi^1[e\text{ is closed}] = \tanh\big(\frac\lambda 2\big)(1-2\calL'_\lambda(0)). 
\end{equation}
\end{enumerate}
\end{lemma}

\begin{proof}
We start with $(1)$.
Observe that~\eqref{equ:inv_odd_even} yields $\hf_c[h(\bfu)] = 1-\hf_c[h(\bfz)]$. 
Thus, we obtain that 
\begin{equation}
\hf_c[h(\bfu)- h(\bfz) ]= 1-2\hf_c[h(\bfz)] . 
\end{equation}
The polarisation is thus exactly equal to $\hf_c[h(\bfu) - h(\bfz)] = 1-2\calL'_\lambda(0)$, which proves item $(1)$.

Let us turn to $(2)$. 
We use a different view of our coupling, again introduced in~\cite{GP23}.
Let $e^\bullet = \{ x_1^\bullet, x_2^\bullet\}$ be a primal edge and $e^\circ = \{ x_1^\circ, x_2^\circ\}$ its dual.
\cite[Theorem 3.1]{GP23} reveals that in the coupling previously described,  
\begin{equation}\label{equ:marginals_rcm_h}
\P[\om(e^\bullet)=1~|~h] = 
\begin{cases}
1 &\text{ if } h(x_1^\circ) \neq h(x_2^\circ) \\
0&\text{ if } h(x_1^\bullet) \neq h(x_2^\bullet) \\
c^{-1} \e^{\frac{\lambda}{2}( h(x_1^\circ) - h(x_1^\bullet))} &\text{ else}  .
\end{cases}
\end{equation}
Indeed, by~\cite[Theorem 3.1]{GP23}, the finite volume weights of $(\om, h)$ in an \emph{even} subdomain $D$ of $\Z^2$ are given by the product over the primal edges $\{x_1^\bullet, x_2^\bullet\}$ of $D^\bullet$ of the terms
\begin{equation}
\exp\big(\frac{\lambda}{4}(-1)^{\ind{\{x_1^\bullet, x_2^\bullet\}\notin \om}}(h(x_1^\circ)+ h(x_2^\circ) - (h(x_1^\bullet)+ h(x_2^\bullet)) \big),
\end{equation}
restricted to configurations $(h,\om)$ on which $h$ is constant on the clusters of $\om$ and of $\om^*$. 
Conditionally on $h$, the states of the primal edges are thus independent, and~\eqref{equ:marginals_rcm_h} follows by an easy computation. 
The extension to infinite-volume and consistency then follow from~\cite[Theorem 3.1]{GP23}, and the couplings are shown to coincide. 

It remains to integrate~\eqref{equ:marginals_rcm_h} over $h$. 
Introduce the following three events
\begin{itemize}
\item $\mathsf{Dis}^\bullet= \{ h(x_1^\bullet) \neq h(x_2^\bullet) \}$,
\item $\mathsf{Dis}^\circ= \{ h(x_1^\circ) \neq h(x_2^\circ) \}$,
\item $\mathsf{Agr} = (\mathsf{Dis}^\bullet  \cup \mathsf{Dis}^\circ )^c$.
\end{itemize}
Those events partition the space, and we obtain by~\eqref{equ:marginals_rcm_h}:

\begin{align*}
2\E[\P[\om(e^\bullet)=1&~|~h] ] - 1\\
& = 2\P[\mathsf{Dis}^\circ] + 2\E[c^{-1} \e^{\frac{\lambda}{2}( h(x_1^\circ) - h(x_1^\bullet))} \ind{\mathsf{Agr}}] -( \P[\mathsf{Dis}^\bullet] +\P[\mathsf{Dis}^\circ] +\P[\mathsf{Agr}]  ) \\ 
&= \P[\mathsf{Dis}^\circ] - \P[\mathsf{Dis}^\bullet]+\E[\ind{\mathsf{Agr}}(2c^{-1} \e^{\frac{\lambda}{2}( h(x_1^\circ) - h(x_1^\bullet))}-1) ].
\end{align*}

By even-odd symmetry~\eqref{equ:inv_odd_even}, $\mathsf{Dis}^\bullet$ and $\mathsf{Dis}^\circ$ have the same probability under $\hf_c$.
It remains to compute $\E[\ind{\mathsf{Agr}}(2c^{-1} \e^{\frac{\lambda}{2}( h(x_1^\circ) - h(x_1^\bullet))} -1)]$. 
The next observation is that since $h(x_1^\circ) - h(x_1^\bullet) \in \{\pm 1\}$, one has
\begin{equation}
2c^{-1} \e^{\frac{\lambda}{2}( h(x_1^\circ) - h(x_1^\bullet))} - 1  = \tanh\big(\frac{\lambda}{2}\big)( h(x_1^\circ) - h(x_1^\bullet)).
\end{equation}
Thus, we obtain that 
\begin{equation}
2\E[\P[\om(e^\bullet)=1~|~h] ] - 1 = \tanh\big(\frac{\lambda}{2}\big)\hf_c[\ind{\mathsf{Agr}}(h(x_1^\circ) - h(x_1^\bullet))].
\end{equation}
For evaluating the right-hand side, we again rely on odd-even symmetry. 
Indeed, consider the random variables
\begin{equation}
X = h(x_1^\circ)-h(x_1^\bullet) \qquad\text{ and }\qquad Y = h(x_2^\circ)-h(x_2^\bullet). 
\end{equation}
On $\mathsf{Dis}^\bullet$ and on $\mathsf{Dis}^\circ$, it is clear that $X+Y = 0$, and on $\mathsf{Agr}$, then $X=Y= h(x_1^\circ) - h(x_1^\bullet)$.
Therefore, 
\begin{multline}
2\E[\P[\om(e^\bullet)=1~|~h] ] - 1 = \tanh\big(\frac{\lambda}{2}\big) \hf_c[\ind{\mathsf{Agr}}(h(x_1^\circ) - h(x_1^\bullet))] \\=  \tanh\big(\frac{\lambda}{2}\big)\hf_c[\frac{X+Y}{2}] = \tanh\big(\frac{\lambda}{2}\big)(1-2\calL'_\lambda(0)).
\end{multline}
The last display follows from item $(1)$.
The proof is complete: indeed, by self-duality of critical FK-percolation
\begin{equation}
\phi^1[e^\bullet \text{ is open} ] - \phi^0[e^\bullet \text{ is open} ] = \phi^1[e^\bullet \text{ is open} ] - \phi^1[e^\bullet \text{ is closed}] = 2\phi^1[e^\bullet \text{ is open} ]-1.
\end{equation}
We obtain
\begin{equation}
\phi^1[e^\bullet\text{ is open} ] - \phi^0[e^\bullet\text{ is open} ] =  \tanh\big(\frac{\lambda}{2}\big)(1- 2\calL_\lambda'(0)). 
\end{equation}
\end{proof}

The value of $\calL_\lambda'(0)$ may now be computed using the Jacobi identities of the Appendix.

\begin{proof}[Proof of Corollaries~\ref{cor:staggered} and~\ref{cor:latent_heat}]
The value of $1-2\calL'_\lambda(0)$ is computed in Proposition~\ref{prop:fourier_evaluation} and given by~\eqref{equ:fourier_pol}.
\end{proof}

\section{Asymptotics as $q \searrow 4$ and comparison with scaling relations}
\label{sec:scaling}
 
The planar FK-percolation model when $q \in [1,4]$ is conjectured to exhibit conformal invariance at criticality, and various thermodynamical quantities such as its specific heat, magnetisation, susceptibility, correlation length, etc. are conjectured to exhibit power-law behaviour when the parameter $p$ approaches $p_c$. This behaviour close to criticality is characterised by the so-called \emph{critical exponents} of the model. 
On the square lattice, the case $q=2$ is special due to the link with the Ising model and its exact solution. 
To mention the main results, the exact computation of the free energy was derived in the groundbreaking~\cite{onsager}, and a closed formula for the magnetisation was derived in~\cite{yang_mag}, allowing to compute the associated exponents.
Conformal invariance of the FK-Ising model was later established in the celebrated~\cite{conformal_Ising}.
We also mention that the exponent ruling the algebraic divergence of the correlation length was derived in~\cite{DGP}. 
When $q\neq 2$, the situation is much less understood; however we refer to the very recent advances in the case $q=4$, for which critical exponents were computed in~\cite{exponents_four_potts} and conformal invariance was established in~\cite{conformal_four_potts}. A remarkable feature of those critical models is that the exponents are related by so-called \emph{scaling relations}.
Those scaling relations were derived in the case $q=1$ by Kesten in the work~\cite{kesten_scaling}, and later proved for general $q\in [1,4]$ in~\cite{scaling_relations}. 
 
Another way of approaching a point of second-order transition is to consider the \emph{critical} FK measures with $q\searrow 4$. 
In this section, we show that some exact asymptotic decays match with the computations of the critical exponents of the four-state Potts model of~\cite{exponents_four_potts} even though the quantities involved \emph{do not decay algebraically} when $q$ tends to 4.
This fact suggests that the scaling relations phenomenon may be robust --- up to logarithmic terms --- and that some of the relations of~\cite{scaling_relations} may hold beyond thermal perturbations of second-order phase transitions in two dimensions.  In particular, all the order parameters considered vanish faster than any polynomial in $q-4$ around $q=4$, and the correlation length admits an essential singularity at the critical point (as should be the case for BKT-type phase transitions, \emph{e.g.} for the classical XY model in two dimensions).

In what follows, define\footnote{The correlation length is defined here as the inverse of the exponential rate of decay of the probability of exiting a primal box of size $n$. 
Easy convexity arguments imply that in our primal lattice setting, this rate of decay corresponds to the rate of decay of the connection probability in the \emph{horizontal} direction (recall that the primal lattice is rotated by $\pi/4$ compared to the classical, straight lattice, for which it would correspond to the rate of decay in a \emph{diagonal} direction).  } the \emph{correlation length} by
\begin{equation}
\xi(q) = \big( \lim_{n\to \infty} -\frac 1 n \log \phi^0_{p_c(q), q}[0 \lra \partial \Lambda^\bullet_n] \big)^{-1},
\end{equation}
where $\Lambda^\bullet_n  = [-n,n]^2 \cap (\Z^2)^\bullet $ is the primal box of radius $n$ centred at 0 in the ambient coordinates.

The following formula was proved in~\cite[Theorem 1.2]{duminil-copin_discontinuity_2021}
\begin{equation}
\frac{1}{\xi(q)} = \lambda + 2\sum_{k=1}^\infty \frac{(-1)^k}{k}\tanh(\lambda k).  
\end{equation}
When $q \searrow 4$, this formula gives
\begin{equation}\label{equ:asymp_xi}
\xi(q) \sim \frac 1 8 \exp\big(  \frac{\pi^2}{\sqrt{q-4}} \big). 
\end{equation}
This external input uses techniques based on the rigorous Bethe ansatz.

Asymptotic analysis of the formulas obtained in this work reveals the following relations, which are derived from the analysis of $\calL_\lambda$ performed in the Appendix. 

\begin{theorem}
\label{thm:scaling_relations}
When $q\searrow 4$,
\begin{itemize}
\item $\theta^\sfw_c(q) \sim 2^{\tfrac 5 8}\xi(q)^{-\tfrac 1 8}$; 
\item $\AT^{\mathsf{free}, +}_{J,U}[\sigma_0 \sigma'_0] \sim 2^{\tfrac 1 8}\xi(q)^{-\tfrac 1 8}$; 
\item $\phi^1[e\emph{\text{ is open}}]-\phi^0[e \emph{\text{ is open}}] \sim \tfrac{\pi}{2\sqrt 2}\xi(q)^{-\tfrac 1 2}$;
\item $\hf_c[h(\bfu) - h(\bfz)] \sim \tfrac{\sqrt 2}{\pi}\xi(q)^{-\tfrac 1 2} \log \xi(q)$.
\end{itemize}
\end{theorem}

\begin{proof}
The displays all follow from the computations of Proposition~\ref{lem:asymp}.
Indeed, as $\sqrt{q-4} = 2\sinh\lambda$, we have that
$\frac{1}{2\lambda} - \frac{1}{\sqrt{q-4}} \to 0$ when $\lambda \to 0$. One may thus safely replace the $2\lambda$ by $\sqrt{q-4}$ in the exponentials.  
Combined with the exact asymptotic of~\eqref{equ:asymp_xi}, the announced results follow. 
 
\end{proof}

The following remark is very similar to the discussion of~\cite{CK97}, in which a heuristic derivation of the critical exponents of the four-state Potts model is proposed from the relations of Theorem~\ref{thm:scaling_relations}.

\begin{remark}

Interestingly, a link can be made with~\cite{scaling_relations} in the following sense. 
Consider the first equation of Theorem~\ref{thm:scaling_relations}.

\begin{itemize}
\item Consider the scaling relation $\theta(p) \asymp \pi^1(\xi(p))$ (proved in~\cite[(1.25), Theorem 1.11]{scaling_relations}). 
The above-mentioned relation holds for planar random-cluster models with $q\in[1,4]$, when $p \searrow p_c$.
In our setting in the ``near-critical'' perturbation given by $q\searrow 4$, it is interesting to ask ourselves if the behaviour is compatible with the asymptotic relation derived in Theorem~\ref{thm:scaling_relations}. 
The answer is (partially) yes: the 1-arm exponent of the four-state Potts model was computed in~\cite{exponents_four_potts} and shown to be equal to $1/8$, matching the relation
$\theta^\sfw_c(q) \approx \pi^1(\xi(q))$ at the level of the exponents. 
Now the reason for writing $\approx$ instead of $\asymp$ in the latter relation is that~\cite{cardy,salas} predict that the critical 1-arm probability for the four-state Potts model exhibits a logarithmic correction to its polynomial decay.
In our case, we see that the relation $\theta^\sfw_c(q) \asymp \xi(q)^{-\tfrac 1 8}$ holds with \emph{no} logarithm.
If the prediction of~\cite{cardy,salas} is correct, the following behaviour should hold, as $q\searrow 4$:
\begin{equation}
\frac{\theta^\sfw_c(q) }{\pi^1_{(q=4)}(\xi(q))} \asymp (\log \xi(q))^{\tfrac{1}{16}} \asymp (q-4)^{-\tfrac{1}{32}}. 
\end{equation}
The second display comes from the asymptotic behaviour of $\xi$ given by~\eqref{equ:asymp_xi}.

\item We also remark that the third equation of Theorem~\ref{thm:scaling_relations} is compatible with the heuristic that $\phi^1[e\text{ is open}]-\phi^0[e \text{ is open}] \approx \Delta(\xi(q))$, where $\Delta$ is the mixing rate of the critical four-state Potts model. 
Indeed, the exponent $\iota$ of $\Delta$ was shown to be equal to $1/2$ in~\cite{exponents_four_potts}.
It is tempting to do the same reasoning as in the previous point and try to infer the generalised Kesten scaling relation $\nu(2-\iota)=1$ (\textbf{(R7)} of~\cite{scaling_relations}) in that setting. 
However, this approach is doomed to fail, as the corresponding relation in~\cite{scaling_relations} is $(p-p_c)\xi(p)^2\Delta_{p_c}(\xi(p)) \asymp 1$. 
Naively replacing $p-p_c$ by $q-4$ would give $q-4 \asymp \xi(q)^{-\frac 3 2}$ which obviously contradicts~\eqref{equ:asymp_xi}.
The $q\searrow 4$ near-critical perturbation is thus of different nature than the thermal perturbation $p\searrow p_c$; 
this fact is well-understood by the Renormalisation Group (RG) computations already existing in the literature. 
\end{itemize}

For detailed references about the RG method, we refer to the physics papers~\cite{nienhuis,cardy,delfino,rychkov}.

\end{remark}

\sectionstarwithouttoc{Acknowledgements}
We thank Hugo Duminil-Copin, Christophe Garban, Alexander Glazman, Ulrik T. Hansen, Karol K. Kozlowski, Piet Lammers, Ioan Manolescu and Romain Panis for useful discussions related to this work.  
This work was funded by ERC grant VORTEX 101043450.
\vspace*{1cm}

\sectionstarwithouttoc{AI disclosure statement}
AI tools were used in this work. More precisely, this project was initiated in 2024, initially relying on a different proof strategy.
By observing Baxter's formula for the magnetisation and Jacobi's triple product identity, the author realised that it was compatible with a discrete Gaussian distribution for the height at 0, and asked Claude Opus 5.5 to prove it. 
It came up with Lemma~\ref{lem:reversal}, and could provide a proof of Theorem~\ref{thm:gaussian}.
We also relied on Claude Opus 5.5 for the computations of Appendix \ref{sec:appendix_jacobi}.
The argument of Section~\ref{sec:finite_vol} was discovered by the author without using AI assistance.
The rest of the mathematical content was developed by the author, and the present manuscript was entirely human-written, except for the two figures, which were generated by Claude Opus 5.5.
The author takes full responsibility for the content of this paper. 
\vspace*{1cm}

\bibliographystyle{amsalpha}
\bibliography{biblio_baxter.bib}
\setcounter{section}{0}
\renewcommand{\thesection}{\Alph{section}}
\renewcommand{\theHsection}{appendix.\Alph{section}}

\setcounter{counterEnvMain}{0}
\setcounter{counterEnvDefault}{0}

\renewcommand{\thecounterEnvMain}{\thesection.\arabic{counterEnvMain}}
\renewcommand{\thecounterEnvDefault}{\thesection.\arabic{counterEnvDefault}}

\providecommand{\theHcounterEnvMain}{}
\providecommand{\theHcounterEnvDefault}{}

\renewcommand{\theHcounterEnvMain}{appendix.\Alph{section}.\arabic{counterEnvMain}}
\renewcommand{\theHcounterEnvDefault}{appendix.\Alph{section}.\arabic{counterEnvDefault}}

\section{Jacobi identities}

\label{sec:appendix_jacobi}

This subsection is dedicated to computations of specific values of the Fourier--Laplace transform of a discrete Gaussian random variable. 
The main ingredient is the following classical Jacobi triple product identity. 
The result is well-known in the theory of thêta functions; a classical reference is for instance~\cite[§21.3]{Whittaker_Watson_1996}.

\begin{proposition}[Jacobi's triple product identity]
For any complex numbers $x,y\in \C$ such that $|x|<1$ and $y\neq 0$, 
\begin{equation}\label{equ:jacobi}
\sum_{n \in \Z}x^{n^2}y^n = \prod_{m=1}^\infty(1-x^{2m})(1+x^{2m-1}y)(1+x^{2m-1}y^{-1}).
\end{equation}
\end{proposition}

In this subsection, we fix $\lambda > 0$ and define the discrete Gaussian random variable $X^\bullet$ having distribution given by, for any $k\in\Z$,
\begin{equation}
\P[X^\bullet = 2k] = \frac{1}{\mathbf{Z}_\lambda} \e^{-\lambda(2k-\frac 1 2)^2} \quad;\quad \P[X^\bullet = 2k+1] = 0.
\end{equation}
Observe that 
\begin{equation}
\mathbf{Z}_\lambda = \sum_{k\in \Z}\e^{-\lambda(2k-\frac 1 2)^2}.
\end{equation}
Recall that by Theorem~\ref{thm:gaussian}, for any $z \in \C$, we have:
\begin{equation}
\calL_\lambda(z) = \E[\e^{zX^\bullet}].
\end{equation}

Gaussian tails ensure that $\calL_\lambda$ defines an entire function in the complex plane. 
We are ready to explicitly compute $\calL_\lambda$, which is the content of the next result.

\begin{proposition}\label{prop:fourier}
For any $z\in\C$,
\begin{equation}\label{equ:fourier}
\calL_\lambda(z) = \prod_{m=0}^\infty \frac{(1+\e^{2z -2\lambda(4m+1)})(1+\e^{-2z -2\lambda(4m+3)})}{(1+\e^{-2\lambda(4m+1)})(1+\e^{-2\lambda(4m+3)})}.
\end{equation}
\end{proposition}

\begin{proof}
Let $z\in\C$ and write 
\begin{equation}
\calL_\lambda(z) = \frac{\sum_{k\in\Z}\e^{2kz}\e^{-\lambda(2k-\frac 1 2)^2} }{\sum_{k\in\Z} \e^{-\lambda(2k-\frac 1 2)^2}} = \frac{\sum_{k\in\Z}\e^{-4\lambda k^2}\e^{2k(z+\lambda)} }{\sum_{k\in\Z}\e^{-4\lambda k^2}\e^{2k\lambda}}.
\end{equation}
Then apply~\eqref{equ:jacobi} to the numerator with $x = \e^{-4\lambda}$ and $y = \e^{2(z+\lambda)}$ and~\eqref{equ:jacobi} to the denominator with $x = \e^{-4\lambda}$ and $y = \e^{2\lambda}$. 
\end{proof}

The explicit values of $\calL_\lambda$ that are needed in this paper are the following.

\begin{proposition}\label{prop:fourier_evaluation}
Let $\lambda > 0$. 
Then, 
\begin{enumerate}
\item 
\begin{equation}\label{equ:fourier_AT}
\calL_\lambda\big( \frac{\i \pi}{2} \big) = \prod_{m\geq 1}\tanh(\lambda(2m-1)).
\end{equation}
\item
\begin{equation}\label{equ:fourier_mag}
\calL_\lambda\big( \frac{\i \pi}{2}-\lambda \big) = \prod_{\substack{m\geq 1 \\ 4 \nmid m}} (1-\e^{-2\lambda m}).
\end{equation}
\item
\begin{equation}\label{equ:fourier_pol}
\calL_\lambda'(0) = \frac 1 2 \Big(1-\prod_{m=1}^\infty \tanh^2(m\lambda)\Big).
\end{equation}
\end{enumerate}
\end{proposition}

\begin{proof}
For $(i)$, evaluate~\eqref{equ:fourier} at $z = \i \frac{\pi}{2}$, so that $\e^{2z} =\e^{-2z} = -1$. 
In that case, the $m$-th factor of~\eqref{equ:fourier} is equal to
\begin{equation}
\frac{1-\e^{-2\lambda(4m+1)}}{1+\e^{-2\lambda (4m+1)}}\frac{1-\e^{-2\lambda(4m+3)}}{1+\e^{-2\lambda (4m+3)}} = \tanh(\lambda(4m+1))\tanh(\lambda(4m+3)). 
\end{equation}
When $m$ runs over the integers, the factors of the product run over all the odd integers, which proves that:
 \begin{equation}
\calL_\lambda\big( \frac{\i \pi}{2} \big) = \prod_{m\geq 1}\tanh(\lambda(2m-1)).
\end{equation}

Item $(ii)$ is similar. Evaluating~\eqref{equ:fourier} at $z = \i \frac{\pi}{2} - \lambda$, so that $\e^{2z} = -\e^{-2\lambda}$, gives the $m$-th factor equal to
\begin{equation}
\frac{(1-\e^{-2\lambda(4m+2)})^2}{(1+\e^{-2\lambda (4m+1)})(1+\e^{-2\lambda (4m+3))}}.
\end{equation} 
The denominator collects all the odd powers of $\e^{-2\lambda}$, and we may write
\begin{align*}
\calL_{\lambda}(\frac{\i\pi}{2}- \lambda) &= \prod_{m=0}^\infty \frac{(1-\e^{-2\lambda(4m+2)})^2}{1+\e^{-2\lambda(2m+1)}} \\
&= \prod_{m=0}^\infty (1-\e^{-2\lambda(2m+1)})(1- \e^{-2\lambda(4m+2)})\\
&= \prod_{\substack{m\geq 1 \\ 4\nmid m}}  (1-\e^{-2m\lambda}).
\end{align*}

Finally, for item $(iii)$. 
Observe that $\calL_\lambda(0) = 1$, so we may compute the logarithmic derivative of $\calL_\lambda$ as follows:
\begin{equation} 
\calL_\lambda'(0) = \frac{\mathrm{d}}{\mathrm{d}z}\Big|_{z=0} \log \calL_\lambda = 2\sum_{n=0}^\infty \big\{\frac{\e^{-2\lambda(4n+1)}}{1+\e^{-2\lambda(4n+1)}} - \frac{\e^{-2\lambda(4n+3)}}{1+\e^{-2\lambda(4n+3)}} \big\}.
\end{equation}
Next, use the power series expansion of the two terms in $t/(1+t)$ to obtain, after gathering the terms, and interchanging the sums
\begin{equation}\label{equ:l'}
\calL'_\lambda(0) = 2\sum_{j=1}^\infty \frac{(-1)^{j-1} \e^{-2j\lambda}}{1+\e^{-4j\lambda}}.
\end{equation}
Jacobi's two-squares Theorem~\cite{jacobi} implies that the right-hand side of~\eqref{equ:l'} is equal to $\frac{1-\vartheta_4(0, \e^{-2\lambda})^2 }{2}$, where
\begin{equation}
\vartheta_4(0,r) = \sum_{n \in \Z} (-1)^n r^{n^2},
\end{equation}
for any $|r|<1$. 
Indeed, the right-hand side is seen to be evaluation at $-\e^{-2\lambda}$ of the generating function of $d_1(n) - d_3(n)$, where $d_i(n)$ is the number of divisors congruent to $i$ mod 4.
This computation is classical; see~\cite{two-square}.
Finally, using Jacobi's triple product identity~\eqref{equ:jacobi}, we observe that 
\begin{equation}
\vartheta_4(0,\e^{-2\lambda}) = \prod_{m=1}^\infty \frac{1-\e^{-2\lambda m}}{1+\e^{-2\lambda m}} = \prod_{m=1}^\infty \tanh(m \lambda). 
\end{equation}
Thus, 
\begin{equation}
1-2\calL_\lambda'(0) = \prod_{m=1}^\infty \tanh^2(m\lambda),
\end{equation}
as announced. 
\end{proof}

\subsection{Asymptotic computations}
\label{sec:appendix_asymp_comp}

This last subsection is dedicated to the asymptotic analysis of the various values of $\calL_\lambda$ as $q \searrow 4$. 

\begin{proposition}\label{lem:asymp}
When $q \searrow 4$, $\lambda \sim \tfrac 1 2 \sqrt{q-4}$, and:
\begin{enumerate}
\item
\begin{equation}
\calL_{\lambda}(\frac{\i\pi}{2}-\lambda) \sim 2\e^{-\frac{\pi^2}{16 \lambda}},
\end{equation} 
\item
\begin{equation}
\calL_{\lambda}\big(\frac{\i\pi}{2}\big) \sim \sqrt{2}\e^{-\frac{\pi^2}{16 \lambda }},
\end{equation}
\item
\begin{equation}
1-2\calL_\lambda'(0)  \sim \frac{2\pi}{\lambda}\e^{ -\frac{\pi^2}{4 \lambda}}.
\end{equation}
\end{enumerate}
\end{proposition}

\begin{proof}
These three asymptotic results follow from the classical Dedekind transformation. 
Define the product, for $t>0$,
\begin{equation}
P(t) = \prod_{n=1}^\infty (1- \e^{-nt}).
\end{equation}
Then, it is known that when $t \to 0$, 
\begin{equation}
P(t) \sim \sqrt{\frac{2\pi}{t}}\exp\big(-\frac{\pi^2}{6t}\big).
\end{equation}
This is due to the modular transformation of the Dedekind eta function (due to Dedekind, 1877; see \emph{e.g.}~\cite[Theorem 3.1]{apostol}). 
Proposition~\ref{lem:asymp} follows by observing that 
\begin{equation}
\calL_{\lambda}(\frac{\i\pi}{2}-\lambda) = \frac{P(2\lambda)}{P(8\lambda)},~\quad \calL_{\lambda}(\frac{\i\pi}{2})=\frac{P(2\lambda)^2P(8\lambda)}{P(4\lambda)^3} \quad\text{ and }\quad 1-2\calL_\lambda'(0) =\frac{P(2\lambda)^4}{P(4\lambda)^2}.
\end{equation}

\end{proof}

\section{A finite-volume argument for localisation and discontinuity}
\label{sec:finite_vol}

This section is dedicated to the proofs of Theorems~\ref{thm:loc_height} and~\ref{thm:discontinuity}. 
Strictly speaking, Theorem~\ref{thm:discontinuity} appears in~\cite{RS20} and its proof uses only elementary inputs.
Moreover, Theorem~\ref{thm:loc_height} is not needed in the proof of any of the other results that we claim. 
Thus, the present section is logically independent of the rest of the paper. 
As explained in the introduction, including this section in the present article allows us to free the proof of Theorem~\ref{thm:gibbs_hf} of arguments based on the exponential decay of the dual connection probabilities in the wired, critical state of FK-percolation, thus making the present article rely only on soft tools; namely analysis of the BKW coupling.

\subsection{The finite-volume BKW coupling}
\label{sec:finite_BKW}

\begin{figure}
	\begin{center}
	\includegraphics[width =\textwidth]{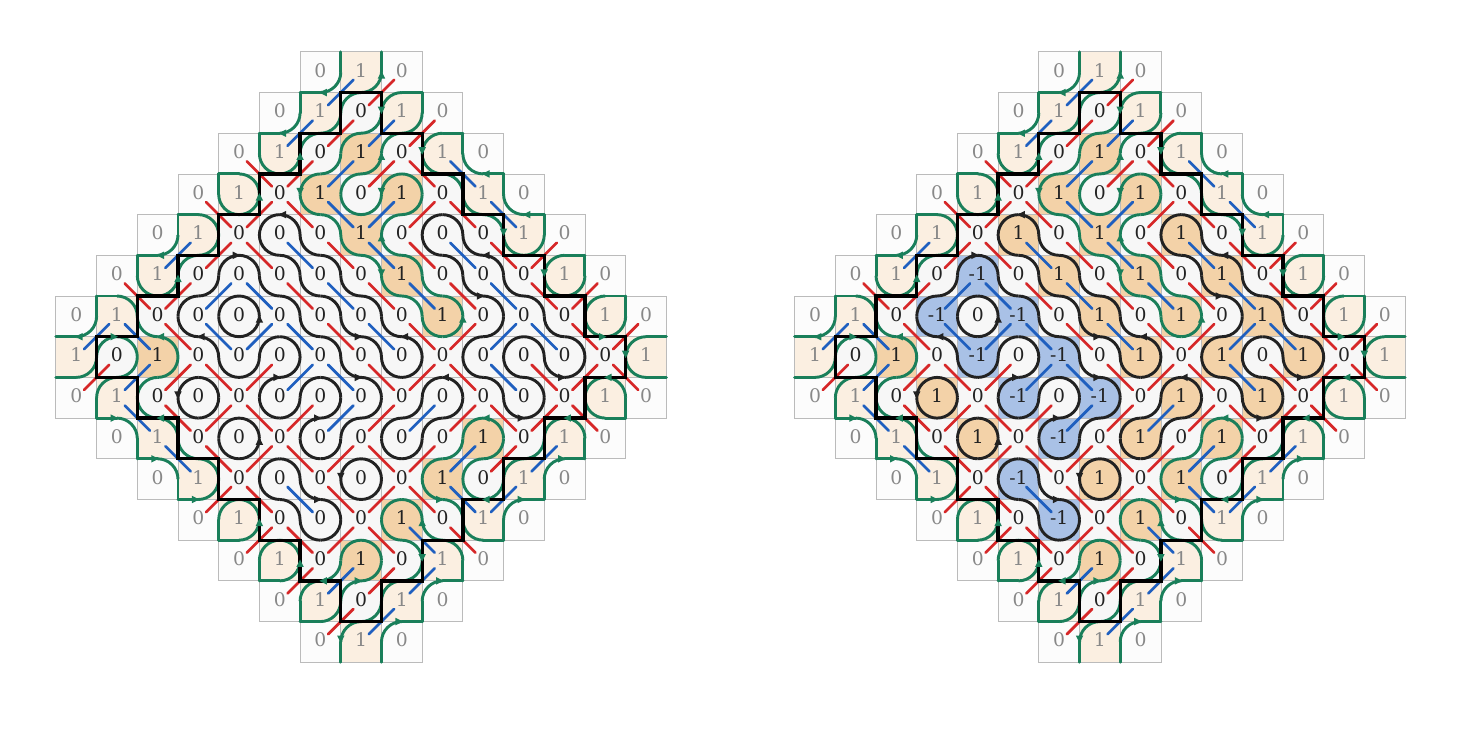}
	\caption{Illustration of the BKW coupling used in finite volume.
	{\scshape left}: Illustration of the computation of the defect function $d_\om$.
	The primal percolation configuration is depicted in red while its dual is in blue. 
	They are associated with their loops, which are depicted in black for the free loops and dark green for the boundary loops. 
	The value of the height at the faces represent the defect $d_\om$: all the faces adjacent to a boundary path which see their height increased by 1 unit are depicted in orange. 
	Alternatively, one may observe that the orientation of the green paths is forced by the boundary conditions. 
	{\scshape right}: Depiction of the full coupling. 
	The free loops are oriented clockwise (resp. counterclockwise) with weight $\e^{-\lambda}$ (resp. $\e^{\lambda}$). 
	The height function is now obtained by increasing (resp. decreasing) the gradient by one unit when crossing a counterclockwise (resp. clockwise) loop from the outside to the inside.
	} 
	\label{fig:BKW}	
	\end{center}
\end{figure}

The BKW coupling is quite sensitive to boundary conditions, and it was noticed in~\cite{GP23,RS20} that if one wants to work with the \emph{pure} flat state of the 6-vertex height function (resp. the \emph{pure} wired state of the FK-percolation measure), then the BKW coupling will yield a \emph{modified} FK-percolation measure (resp. 6-vertex height function measure) in which that weight of the clusters touching the boundary (resp. the $\frakc$-type vertices touching the boundary) need to be changed. 
In what follows, we work with the first alternative, as our Theorem~\ref{thm:loc_height} concerns the pure flat state of the 6-vertex height function. 
We invite the reader to consult Figure~\ref{fig:BKW}, which should ease the exposition of the coupling.  

\subsubsection{Direct coupling between $\om$ and $h$}

We follow~\cite{GP23} for the exposition of the coupling. 
Fix a finite domain $D \subset F(\Z^2)$, the complement of which is connected.
Recall that $V(D)$ denotes the set of vertices of the original lattice $\Z^2$ made of all the corners of the faces of $D$. 
Let $D^\bullet$ (resp. $D^\circ$) denote the graph with vertex set made of the centers of the even (resp. odd) faces of $D$ and of the even (resp. odd) faces outside of $D$ that have at least one their four corners belonging to $V(D)$.
The edge set of $D^\bullet$ (resp. $D^\circ$) consists in edges joining the centers of two vertices of $\Z^2$ such that the two even (resp. od) faces they are a corner of are vertices of $D^\bullet$ (resp. $D^\circ$). 
Let us adopt the following notation. By construction, for any $v \in V(D)$ there exists a unique edge of $D^\bullet$ (resp. of $D^\circ$) which mid-point is $v$. 
We call this edge $e_v^\bullet \coloneqq \{ f_{1,v}^\bullet, f_{2,v}^\bullet \}$ (resp. $e_v^\circ \coloneqq \{ f_{1,v}^\circ, f_{2,v}^\circ \}$).
The order chosen for distinguishing between $f_{1,v}$and $f_{2,v}$ does not affect the proofs below; we make it arbitrary.

Let $\om$ be a percolation configuration on $E(\D^\bullet)$. 
Its dual configuration $\om^*$ is defined on $E(D^\circ)$. 
Let $h$ be a height function on $D$. 
We say that $\om$ and $h$ are \emph{compatible} and write $h\sim \om$ if for every $v \in V(D)$, 
\begin{itemize}
\item $\om(e_v^\bullet) = 1 \Rightarrow h(f_{1,v}^\bullet) = h(f_{2,v}^\bullet)$.
\item $\om^*(e_v^\circ) = 1 \Rightarrow h(f_{1,v}^\circ) = h(f_{2,v}^\circ)$.
\end{itemize}
That way, for $\om$ to be compatible with $h$, $\om(e^\bullet_v)$ and $\om^*(e^\circ_v)$ can have a unique value for any $v$ which is not of $\frakc$-type for $h$, while there is no constraint for a $\frakc$-type vertex.

Now define the following measure supported on pairs of percolation and height functions such that $h$ coincides with $h^{\{0,1\}}$ outside of $D$:
 
 \begin{equation}\label{equ:def_coupling}
 \P_{D,\lambda}[ (\om,h) ] \propto \ind{\om\sim h}\prod_{v\in V(D)} \exp(\tfrac{\lambda}{4}(h(f_{1,v}^\circ)+h(f_{2,v}^\circ) - h(f_{1,v}^\bullet) - h(f_{2,v}^\bullet))(-1)^{\ind{e_v^\bullet\notin\om}}).
 \end{equation}
 The coupling has the following property
 \begin{lemma}
 Let $\lambda>0$ and $c>2$ be related by~\eqref{equ:link_lambda_c}. 
 Then, the $h$-marginal of $\P_{D,\lambda}$ is distributed according to $\hf^{\{0,1\}}_{D,c}$.
 \end{lemma}
 \begin{proof}
 This computation was made in~\cite[Theorem 3.1]{GP23}.
 They also proved that the $\om$-marginal is a critical FK-percolation with modified boundary-clusters weight; we shall not need this fact here. 
 \end{proof}
 
\subsubsection{Loop interpretation}

It is convenient to interpret this coupling by introducing by interpreting $\om$ as a \emph{loop configuration}. 
This is by now classical in infinite-volume, and we shall be brief. 
We refer to~\cite{RS20} for a comprehensive account on the BKW coupling and its loop interpretation. 
Let $(\om,h)\sim \P_{D,\lambda}$. 
At any internal vertex $v \in V(D)$, exactly one of $\om(e_v^\bullet )$ and $\om^*(e_v^\circ)$ is equal to one.
We draw two pair of quarter arcs on the four adjacent vertices at $v$, that ``bounce'' at the open edge (see Figure~\ref{fig:BKW}). 
The resulting configuration may be partitioned in two classes: loops that are fully contained in $D$, and paths that contain an edge external to $D$.
We call the first class the \emph{free loops} and the second one the \emph{boundary paths}. 
In Figure~\ref{fig:BKW} {\scshape left}, free loops are depicted in black, while boundary paths are in green. 
Observe that the loop configuration is measurable with respect to $\om$. 
The specific choice of the weights implies the following remarkable property, reminiscent of the coupling described in Proposition~\ref{prop:coupling}. 

\begin{lemma}\label{lem:defect}
Let $\lambda>0$ and $c>2$ be related by~\eqref{equ:link_lambda_c}. 
Let $\om$ be sampled according to the marginal of $\P_{D,\lambda}$.
Consider a family of independent random signs $B_\calL \in \{\pm 1\}$, indexed by the set of free loops of $D$, with distribution given by
\begin{equation}
\P[B_\calL = 1 ] = 1 - \P[B_\calL = -1] = \frac{\e^\lambda}{\e^{-\lambda}+\e^{\lambda}}.
\end{equation}
Then, there exists a \emph{defect function} $d_\om : F(D) \to \{0,1\}$, measurable with respect to $\om$, such that for any face $f $ of $D$, conditionally on $\om$,
\begin{equation}
h(f) = d_\om(f) + \sum_{\calL \text{ free loops surrounding }f} B_\calL. 
\end{equation} 
\end{lemma}

\begin{proof}

Let $h$ be compatible with $\omega$. 
Along either side of a loop arc, the height is constant. 
In particular, the heights on the two sides of a boundary path are determined by $\omega$: 
at an endpoint
they are the prescribed heights $0$ and $1$ of the two exterior faces.

For any free loop $\calL$, let $B_\calL$ be the height on its inner side minus
that on its outer side, so that $B_\calL\in\{-1,1\}$. 
Since the complement of $D$ is connected, no free loop surrounds an exterior face, nor can a boundary path lie inside a free loop.
For every face $f$, put
\begin{equation}
  d(f)=h(f)-\sum_{\calL \text{ free loops surrounding }f} B_\calL.
\end{equation}
Across a free loop the jump of $h$ is exactly cancelled by that of the
corresponding summand. To determine $d(f)$, follow a fixed path of
adjacent faces from $f$ to the exterior, stopping just before crossing
the first boundary path, or upon reaching the exterior if no such
crossing occurs. Along this initial segment $d$ is constant. At the
stopping face it equals the prescribed exterior height or the height
on the encountered side of the boundary path, since neither is enclosed
by a free loop. In either case its value belongs to $\{0,1\}$ and is
determined by $\omega$ alone. We may therefore write $d=d_\omega$.

It remains to determine the conditional law of the signs. 
This is classical and follows from the usual BKW observation~\cite{BKW,RS20}. 
We nevertheless provide a quick explanation.
Reversing the increment of a free loop $\calL$ amounts to subtracting twice its sign from every height inside it.
This preserves the exterior data and compatibility and changes no
other loop increment. 
Thus all sign choices occur, and the formula for $d_\om$ gives uniqueness for each
choice. 
The rest is totally standard: if $a$ is the common height on the open diagonal centred at a vertex $v$ and $b_1, b_2$ are the other two heights, the local exponent in~\eqref{equ:def_coupling} is 
$\exp(\tfrac \lambda 4 ((b_1-a) + (b_2-a)))$
We can interpret each difference as corresponding to one turn. 
It is clear that the counterclockwise (resp. clockwise) turns at $v$ correspond to $\e^{\lambda/4}$ (resp. $\e^{-\lambda/4}$) in that convention.
This concludes the proof, as boundary values are fixed, and any counterclockwise (resp. clockwise) loop has four more counterclockwise (resp. clockwise) turns than clockwise (resp. coutnerclockwise) turns. 
\end{proof}

Once again we refer to Figure~\ref{fig:BKW}, {\scshape left} for illustration:
the value of the defect function $d_\om$ is given on $D$: the orange faces of $D$ correspond to a defect of +1 and the white face to a 0 defect. 

\subsection{Localisation of the height function with $\{0,1\}$ boundary conditions}
\label{sec:loc}

We are ready to prove Theorem~\ref{thm:loc_height}. 
We first observe that the finite-volume BKW coupling described above provides the lower tails for free. 

\begin{lemma}\label{lem:lower_tails}
Let $\lambda>0$ and $c>2$ be related by~\eqref{equ:link_lambda_c}.
For any domain $D$ such that $F(\Z^2)\setminus D$ is connected, any face $f\in D$ and any $k \in \Z_{>0}$,
\begin{equation}
\hf_{D,c}^{\{0,1\}}[h(f) \leq -k] \leq  \e^{-2\lambda k}. 
\end{equation}
\end{lemma} 

\begin{proof}
Consider the coupling $\P_{D,\lambda}$ previously introduced, and work conditionally on the configuration $\om$. 
Then, as $d_\om \geq 0$, we get that 
\begin{equation}
 \P_{D,\lambda}[h(f) \leq -k ~|~\om ] \leq \P_{D,\lambda}[ \sum_{\calL \text{ free loops surrounding }f} B_\calL \leq -k ~|~\om ]. 
\end{equation}
Recall that $B_\calL$ are i.i.d. copies of the random variable $B$ with distribution
\begin{equation}
\P[B = 1 ] = 1 - \P[B = -1] = \frac{\e^\lambda}{\e^{-\lambda}+\e^{\lambda}}.
\end{equation}
Observe that such a random variable satisfies $\E[\e^{-2\lambda B}]=1$. 
The exponential Markov inequality thus implies that 
\begin{equation}
\P_{D,\lambda}[ \sum_{\calL \text{ free loops surrounding }f} B_\calL \leq -k ~|~\om ]\leq\e^{-2\lambda k}.
\end{equation}
Integrating over $\om$ concludes the proof. 
\end{proof}

We conclude with the proof of Theorem~\ref{thm:loc_height}.

\begin{proof}[Proof of Theorem~\ref{thm:loc_height}]
The first half of the Theorem is provided by Lemma~\ref{lem:lower_tails}.
We thus need to bound the upper tails of $h$ under $\hf_{D,c}^{\{0,1\}}$.
Introduce the transformation of $\Z^2$ given by 
\begin{equation}
\sigma : (i,j)\in \Z^2 \mapsto (1-i,j)\in\Z^2.
\end{equation}
For a height function $h$, define $\tilde h = 1 - h\circ\sigma$. 
The crucial observation due to~\cite{GP23} is the following:
if $h \sim \hf^{\{0,1\}}_{D,c}$, then $\tilde h \sim \hf^{\{0,1\}}_{\sigma(D), c}$.
Indeed, the observation follows by noticing that :
\begin{enumerate}
\item The operation $h \mapsto \tilde h$ leaves the function $h^{\{0,1\}}$ invariant. 
\item The operation $h\mapsto \tilde h$ preserves the $\frakc$-type vertices.
\end{enumerate}
Fix a domain $D$, an internal face $f$ of $D$ and a non-negative integer $k$. 
We obtain that
\begin{equation}
\hf_{D,c}^{\{0,1\}}[h(f) > k] \leq \hf_{\sigma(D),c}^{\{0,1\}}[h(\sigma(f)) < -k+1]. 
\end{equation}
The conclusion follows applying Lemma~\ref{lem:lower_tails} and a basic union bound. 
\end{proof}

\subsection{Structure of the wired FK measure }
\label{sec:structure}
We turn to the results for the FK-measure. 
\begin{proof}[Sketch of proof of Theorem~\ref{thm:discontinuity}]
The positive magnetisation statement is proved in~\cite{RS20}, without appealing to the Bethe ansatz or to the dichotomy result of~\cite{DC_continuity}. 

\medskip
\noindent
We do not resist noticing that Theorem~\ref{thm:loc_height} allows to re-prove the positivity of the magnetisation \emph{via} the following short argument:
the $\om$-marginal of the coupling $\P_{D,\lambda}$ is distributed as an FK-model with modified weights for the clusters touching the boundary (see~\cite[Theorem 3.1]{GP23}). Call its distribution $\nu_D$.
The tightness of the height distribution at a face may easily be shown to prove the tightness of the number of loops surrounding a given face. This implies that for any subsequential limit of $\nu_D$, that we refer to as $\nu$, one of the primal or of the dual configuration needs to percolate almost surely.
We use the monotonicity results of~\cite{RS20} (see also~\cite{GP23}) to argue that $\phi^0 \preccurlyeq \nu \preccurlyeq \phi^1$.
Thus we obtain that
\begin{equation}
1\leq \nu[\{\om\text{ percolates} \} \cup \{\om^*\text{ percolates}\}] \leq \phi^1[\om\text{ percolates}]+\phi^0[\om^*\text{ percolates}].
\end{equation}
By self-duality, the right-hand side is twice the percolation probability in the wired measure. 
Ergodicity thus implies that $\phi^1$ percolates almost surely.

\medskip
\noindent 
The claims regarding the structure of the primal and dual clusters are now extremely classical. 
We proved that $\phi^1$ percolates, and by a standard Burton--Keane argument, the infinite cluster under is $\phi^1$-almost surely unique. 
The classical Zhang argument in two dimensions implies that the dual of $\om \sim \phi^1$ cannot percolate either. 
\end{proof}

\subsection{Theorem~\ref{thm:gibbs_hf} and Proposition~\ref{prop:coupling} without Bethe ansatz nor dichotomy}
\label{sec:free}

We now explain how Theorem~\ref{thm:gibbs_hf} may be made free of the exponential decay of the dual connection probabilities in the wired critical FK-percolation state. 
This is a sketch of proof rather than a fully rigorous argument, as we do not want to re-perform the whole analysis of~\cite[Section 6]{GP23}. 

We will follow the arguments of~\cite[Section 6]{GP23}. 
In fact, the above-mentioned exponential decay is used twice:
\begin{enumerate}
\item Once for the proof of the localisation of the height function in finite domains. This is the content of~\cite[Subsection 6.1]{GP23}.
\item Once in the proof of~\cite[Lemma 6.2]{GP23}.
\end{enumerate}

\medskip
\noindent
Point (1) may be replaced by our Theorem~\ref{thm:loc_height}.
Note that it is even more precise as we do not only bound the variance of the height at 0, but also provide exponential tails which are uniform in the domain considered. 
Thus, the first item of~\cite[Theorem 2.1]{GP23} is a direct consequence of Theorem~\ref{thm:loc_height}.

\medskip
\noindent
For point (2), we observe that exponential decay is not necessary to the proof of~\cite[Lemma 6.2]{GP23}.
Indeed, the tails are only used by the authors to find some circuits crossing large annuli and connecting to infinity.
We claim that this can be proved only based on Theorem~\ref{thm:discontinuity}. 
Indeed, choose two scales $r,N \geq 0$ large enough so that
\begin{enumerate}
\item $\phi^1[ \Lambda_r \cap \calC_\infty \neq \emptyset ] > 1- \eps$.
\item  $\phi^1[ \text{All the dual clusters touching }\Lambda_r \text{ are contained in }\Lambda_{N-1} ] > 1-\eps$. 
\end{enumerate}
The existence of these scales follow by Theorem~\ref{thm:discontinuity}. 
Planar duality then implies that if those two events occur, then there exists an open circuit in $\Lambda_N$ surrounding $\Lambda_R$ that is connected to infinity.
Furthermore, this is true in any of the finite-volume measures (extended outside of their domains) by monotonicity. 
The argument of~\cite[Lemma 6.2]{GP23} then follows\footnote{~\cite{GP23} actually uses an open circuit in $\Lambda_{2N}$ surrounding $\Lambda_N$ and connected to infinity. This would not be obtainable with our soft input, but the reader may convince themselves that such a choice of dyadic scales is not necessary for the proof.} --- except for the claim about the diameters of the non-zero cluster heights, which we do not need in this paper. 

\medskip
\noindent
The remainder of the arguments of~\cite[Section 6]{GP23} can be checked to rely only on softer tools, namely monotonicity and coupling arguments, that do not use any exponential decay.

\end{document}